\documentclass[12pt,english]{amsart}
\usepackage[normalem]{ulem}
\usepackage{mathabx}
\usepackage{braket}
\usepackage{bbm}
\usepackage[T1]{fontenc}
\usepackage{amsfonts}
\usepackage{mathrsfs}
\usepackage{stmaryrd}
\usepackage{upgreek}
\usepackage{textcomp}
\usepackage[utf8]{inputenc}

\usepackage{extarrow}
\usepackage{enumerate}
\usepackage{enumitem}
\usepackage{braket}
\usepackage{graphicx}
\usepackage[colorlinks=true, linkcolor=blue]{hyperref}
\usepackage{latexsym}
\usepackage{mathtools}
\usepackage{mathtext}
\usepackage{amsmath}
\usepackage{amssymb}
\usepackage{amsthm}
\usepackage{tikz}
\usepackage{tikz-cd}
\usepackage[all,cmtip]{xy}
\usepackage[mathscr]{eucal}
\usepackage[toc,page]{appendix}
\usepackage{a4wide}
\usepackage[
backend=biber,
style=alphabetic-verb,
isbn=false, doi=false, url=false
]{biblatex}
\AtEveryBibitem{%
  \clearfield{addendum}%
  \clearfield{howpublished}%
}

\usepackage{csquotes}
\MakeOuterQuote{"}

\usepackage[colorinlistoftodos]{todonotes}
\setuptodonotes{fancyline}
\usepackage{setspace} 
\newcommand{\tinytodo}[2][]
{\todo[caption={#2}, size=\tiny, #1]{\renewcommand{\baselinestretch}{0.5}\selectfont#2\par}}

\usetikzlibrary{arrows}
\usetikzlibrary{matrix}
\usetikzlibrary{shapes}
\usetikzlibrary{snakes}
\usetikzlibrary{matrix}

\DeclareMathOperator{\End}{\textup{End}}

\DeclareMathOperator{\GL}{{\rm GL}}

\DeclareMathOperator{\PGL}{{\rm PGL}}

\DeclareMathOperator{\Spec}{\textup{Spec}}

\DeclareMathOperator{\et}{\textup{et}}

\DeclareMathOperator{\ord}{\textup{ord}}

\theoremstyle{plain}
\newtheorem{thm}{Theorem}[section]
\newtheorem*{thm*}{Theorem}
\newtheorem{lem}[thm]{Lemma}

\newtheorem{prop}[thm]{Proposition}

\theoremstyle{remark}

\newtheorem*{rmk*}{Remark}

\theoremstyle{definition}
\newtheorem{defn}{Definition}[section] 

\newtheorem*{const*}{Construction}
\newtheorem{conv}[defn]{Conventions}

\numberwithin{equation}{section}

\theoremstyle{plain}
\newtheorem{thmI}{Theorem}
\newtheorem{thmII}{Theorem}
\newtheorem{thmIII}{Theorem}
\newtheorem{thmIV}{Theorem}
\newtheorem{thmV}{Theorem}

\newtheorem*{ack}{Acknowledgement}
\newtheorem*{ai}{AI disclosure}

\def \fppf {{\textup{fppf}}}

\global\long\def\A{\mathbb{A}}

\global\long\def\F{\mathbb{F}}

\global\long\def\N{\mathbb{N}}

\global\long\def\PP{\mathbb{P}}

\global\long\def\Z{\mathbb{Z}}

\global\long\def\arr{\longrightarrow}

\global\long\def\shO{\mathcal{O}}

\global\long\def\L{\textup{L}}

\newcommand{\G}{{\mathbb G}}

\renewcommand{\P}{{\mathbb P}}

\newcommand{\sA}{{\mathcal A}}

\newcommand{\sE}{{\mathcal E}}

\newcommand{\sM}{{\mathcal M}}

\newcommand{\sO}{{\mathcal O}}

\newcommand{\sS}{{\mathcal S}}

\renewcommand{\et}{\textup{\'et}}

\newcommand{\Gal}{{\rm Gal}}

\newcommand{\Hom}{\operatorname{Hom}}

\newcommand{\Ker}{\operatorname{Ker}}

\newcommand{\NN}{\textup{N}}

\newcommand{\Pic}{\operatorname{Pic}}

\newcommand{\Vect}{\text{\sf Vect}}

\newcommand{\SL}{{\rm SL}}
\newcommand{\Nm}{\operatorname{Nm}}
\newcommand{\Bun}{\operatorname{Bun}}

\usepackage{xcolor}

\newcommand{\Otabe}[1]{\textcolor{violet}{[Otabe: #1]}}

\begin{document}

\title[Frobenius Trivial Bundles]{
Frobenius-trivial bundles and variation of the local fundamental group schemes 
of curves in characteristic two
}

\author{Lingguang Li}
\email{lilg@tongji.edu.cn}
\address{School of Mathematical Sciences, Key Laboratory of Intelligent Computing and Applications (Tongji University), Ministry of Education, Shanghai 200092, China}

\author{Shusuke Otabe}
\email{shusuke.otabe@nitech.ac.jp}
\address{Department of Mathematics, Graduate School of Engineering, Nagoya
Institute of Technology, Aichi, Japan}
	
\author{Lei Zhang}
\email{zhanglei85@mail.sysu.edu.cn}
\address{Sun Yat-Sen University,
    School of Mathematics (Zhuhai),    
    Zhuhai, 
    Guangdong Province, China}

 \date{\today}

\makeatletter 
\providecommand\@dotsep{5} 
\makeatother 

\setcounter{section}{0}

\begin{abstract}
We construct parameter stacks of stable bundles with trivial determinant whose pullbacks under an iterate of Frobenius are trivial in every characteristic $p>0$ and for every rank $r\ge 2$. These stacks are of finite type, and their images in the moduli stack $\mathcal M_g$ of curves of genus $g\ge 2$ form an increasing sequence of constructible loci. In the case where $p=r=2$, we prove that these loci give rise to closed subsets of the moduli space of curves. We also establish that the least finite trivialization level is
unbounded among ordinary genus-two
curves over $\overline{\mathbb F}_2$.
\end{abstract}

\maketitle


\section*{Introduction}

Let $k$ be an algebraically closed field of characteristic $p>0$. Let $g\ge 2$ be an integer. Let $\mathcal M_{g}\to\Spec k$ be the moduli stack of smooth projective connected curves over $k$ of genus $g$ and $|\mathcal M_g|$ the associated topological space. 
Motivated by the work of Pauly \cite{Pauly}, 
we consider the following loci in $|\mathcal M_g|$; see \S\ref{subsec:Z_r,t} for details: 
\[
Z_{r,1}\subseteq Z_{r,2}\subseteq\cdots\subseteq Z_{r,t}\subseteq\cdots\subseteq |\mathcal M_g|
\]
defined by
\[
Z_{r,t}:=\{[X]\in |\mathcal M_g|: s_X^{r,t}>0\},
\]
where for any smooth projective curve $X$ of genus $g$ over $k$, we define the invariants $s_X^{r,t}$ to be
\[
s_{X}^{r,t}:=
\#\left\{
E:\, 
\text{$E$ is a stable rank $r$ bundle with $\operatorname{det}E\simeq\sO_X$ and $F_X^{t*}E\simeq\sO_X^{\oplus r}$}
\right\}/\simeq
\]
for $r\ge 2$, $t\ge 1$. 
Since a vector bundle trivialized by pullback along the $t$-fold iterate of absolute Frobenius $F_X^{t*}$ is also trivialized by $F_X^{(t+1)*}$, we have $s_X^{r,t}\le s_X^{r,t+1}$, hence the inclusions $Z_{r,t}\subseteq Z_{r,t+1}$. 
Thus the first Frobenius level at which stable Frobenius-trivial vector bundles occur, as well as their cardinalities on a fixed curve, which may be infinite, under iteration of Frobenius, gives numerical information attached to the curve $X$.

It is natural to ask whether these loci provide a nontrivial increasing filtration of $|\mathcal M_g|$ by geometrically meaningful subsets. In this paper, we address this problem. As the first main result, we show the constructibility for each locus:

\begin{thmI}[cf. \S\ref{subsec:constructible}]\label{thm-int:general-stack}
For every fixed $r\ge 2$, the loci $Z_{r,t}$, as $t$ varies, form
an increasing sequence of constructible subsets of $|\mathcal M_g|$.
\end{thmI}

For the proof, we introduce the parameter stack $\mathcal F_{r,t}$ of stable rank two bundles with trivial determinant trivialized by the $t$-th power of Frobenius for any $r\ge 2$ and $t\ge 1$ (see Definition \ref{def:ft-stack}), and establish the constructibility for them.

In \S\ref{sec:char2-closedness}, we focus on the rank two loci $Z_{2,t}$ in characteristic $p=2$. As the main result of this specific case, we establish the closedness for the loci:

\begin{thmII}[cf. \S\ref{subsec:char2-closedness}]\label{thm-int:char2-closedness}
Suppose that $p=r=2$. For every $t\geq1$, the locus $Z_{2,t}$ is closed
in $|\mathcal M_g|$ and supports a canonical reduced closed substack.
Moreover, we have 
\[
Z_{2,1}=\{[X]\in |\mathcal M_g|:a(X)\geq2\}\quad\text{and}\quad
|\mathcal M_g\setminus\mathcal M_g^{\mathrm{ord}}|\subset Z_{2,2}.
\]
\end{thmII}

Here, $a(X)$ denotes the $a$-number for the curve $X$; see \S\ref{subsec:B_X}. The last inclusion is equivalent to saying that any non-ordinary genus $g$ curve $X$ necessarily admits a stable rank-two bundle $E$ with $\operatorname{det}E\simeq\mathcal O_X$ and $F_X^{2*}E\simeq\mathcal O_X^{\oplus 2}$, which is established in Proposition \ref{prop:nonordinary}. This reduces the proof of Theorem \ref{thm-int:char2-closedness} to the closedness of the loci $Z_{2,t}$ on the ordinary locus $|\mathcal M_g^{\rm ord}|$. 
For the closedness as well as the description of the first level locus $Z_{2,1}$, we make use of the sheaf of locally exact differential forms $B_X$ in the sense of \cite[\S4.1]{Ray82}; see Proposition \ref{prop:split}. It then turns out that our approach yields a precise criterion for determining whether a given ordinary curve belongs to each locus $Z_{2,t}$; see Lemma \ref{lem:char2-closedness}, which is a main ingredient for the proof of the closedness of the loci $Z_{2,t}$. Moreover, as one application of the criterion for ordinary curves, one can deduce the following result from the earlier work due to Laszlo and Pauly \cite{LP02} for no vanishing theta-null curves in characteristic $p=2$ together with the $p$-adic monodromy theorem \cite[Prop.~4.8]{AP08}:

\begin{thmIII}[cf. \S\ref{subsec:generic curve}]\label{thm-int:generic curve}
Suppose that $p=r=2$. Let $X$ be the geometric generic curve of genus $g\ge 2$. Then we have $[X]\not\in Z_{2,t}$ for every $t\ge 1$. 
\end{thmIII}

In the final section \S\ref{subsec:unbounded} of the present paper, we further restrict our attention to the case of genus $g=2$. Here, we first establish the unboundedness of the loci $Z_{2,t}$ on $|\mathcal M_2|$ in the case of $k=\overline{\mathbb{F}}_2$. We apply Kani's construction of genus-two curves with elliptic subcovers \cite{Kani97} together with Igusa's theorem \cite[Cor.~12.6.2(1),(2)]{KM85} to produce infinitely many $\overline{\mathbb{F}}_2$-points in the union $\bigcup_{t\ge 1} Z_{2,t}$ that are not contained in any single $Z_{2,t}$:

\begin{thmIV}[{\rm cf.~\S\ref{subsec:unbounded}}]\label{thm-int:Sigma}
Suppose that $g=2$ and $k=\overline{\mathbb{F}}_2$. 
There exist infinitely many integers $t$ such that $Z_{2,t}\subsetneq Z_{2,t+1}$ in $|\mathcal M_{2,\overline{\mathbb{F}}_2}|$. 
\end{thmIV}

The present work was initiated by the idea that the argument of \cite{Pauly} could be used to capture the variation of the local fundamental group scheme. Here the local fundamental group scheme is the maximal pro-local quotient of the Nori fundamental group scheme \cite{Nori82}; see \cite{MS08}, \cite[\S2]{RTZ2017}. Recall that Frobenius-trivial vector bundles on $X$ are closely related, via Tannaka duality, to $k$-linear representations of the local fundamental group scheme $\pi^{\rm loc}(X)$. In particular, variation of the numbers $s_X^{r,t}$ in families of curves provides a possible way to detect variation of the local fundamental group scheme over the coarse moduli space $M_g(k)$; see Lemma \ref{lem:Invariant of the fundamental group}. Indeed, as a consequence of Theorem \ref{thm-int:Sigma} in this direction, one can obtain the following:

\begin{thmV}[cf.~\S\ref{subsec:unbounded}]\label{thm-int:local pi}
The local
fundamental group schemes of ordinary smooth projective curves of genus $g=2$ over $\overline{\mathbb F}_2$ have infinitely many distinct $\overline{\mathbb F}_2$-isomorphism classes of affine $\overline{\mathbb{F}}_2$-group schemes.
\end{thmV}

\begin{ack}
The first named author was supported by Applied Basic Research Programs of
Science and Technology Commission Foundation of Shanghai Municipality
(22JC1402700). The second named author was supported by JSPS KAKENHI Grant
Number JP24K16894, which supported his visit to Tongji University, during which this research project was initiated. 
The third named author was partially supported by the General Program of the National Natural Science Foundation of China (Grant No.~12671059) and the Guangdong Basic and Applied Basic Research Foundation (Grant No.~2025A1515012175).
\end{ack}

\begin{ai}
During the course of this work, we first used a generative AI tool (GPT-6.1 Sol), 
which provided a proof of the closedness of the loci $Z_{2,t}$ 
in case of $p=g=2$, using the sheaf $B_X$ as well as the associated theta divisor $\Theta_B$. By this point, the AI tool had also provided a proof of Thm.\ \ref{thm-int:generic curve} for $g=2$, using the $p$-adic monodromy theorem. 
We then asked whether the closed loci stabilizes. 
Again, the AI tool provided a proof, making use of the construction due to Kani. We then turned to the question of whether either of the
restrictions to $g=r=2$ could be removed. Through a series of
exchanges with the AI tool (GPT-6 Astra), we developed an argument using a central extension
of group schemes arising from the first Frobenius kernel of $\mathrm{SL}_2$ and, for nonordinary curves, a construction involving
the Picard schemes of $\alpha_2$ or $\mu_2$-torsors. We also used the AI tool to complete the monodromy argument in
the proof of Thm.\ \ref{thm-int:generic curve} for arbitrary genus. The resulting arguments were subsequently examined, revised, and organized by the authors into the form presented in this paper. The authors take full responsibility for the mathematical correctness and the entire content of the paper.
\end{ai}

\section{The parameter stacks in arbitrary characteristic and rank}\label{sec:general-stacks}

\subsection{Conventions and existence loci}\label{subsec:Z_r,t}

Let $k$ be an algebraically closed field of characteristic $p>0$, and
let $g\geq2$. Write $\mathcal M_g$ for the stack of smooth proper
geometrically connected curves of genus $g$ over $k$, and
$\mathcal M_g^{\mathrm{ord}}$ for its ordinary open substack.
Stability means geometric slope stability in the sense of \cite[Definitions 1.2.9 and 1.2.11]{Huybrechts-Lehn2010}. 
For a curve $X/k$ and
$r,t\geq1$, let $S_0(X,r,t)$ be the set of isomorphism classes of
stable rank $r$ bundles $E$ with $\det E\simeq\shO_X$ and
$F_X^{t*}E\simeq\shO_X^{\oplus r}$, where $F_X\colon X\to X$ is the absolute
Frobenius on $X$. We set 
\[
s_X^{r,t}:=\#S_0(X,r,t).
\]

The existence locus
\begin{equation}\label{eq:def of Z_{r,t}}
Z_{r,t}:=\{[X]\in|\mathcal M_g|:s_X^{r,t}>0\}
\end{equation} 
is well defined
on the topological space $|\mathcal M_g|$ of the stack. Indeed, for algebraically
closed fields $K\subset L$ and a curve $X/K$, one has
$s_X^{r,t}>0$ if and only if $s_{X_L}^{r,t}>0$. The forward
implication is base change. 
Conversely, suppose that
$X_L$ admits a geometrically stable rank-$r$ vector bundle $E_L$,
together with isomorphisms $\det E_L\simeq\mathcal O_{X_L}$ and $F_{X_L}^{t*}E_L\simeq\mathcal O_{X_L}^{\oplus r}$. By the functoriality of absolute Frobenius, these data descend to
$X_A$ for some finitely generated $K$-subalgebra $A\subseteq L$,
after enlarging $A$ if necessary. After replacing $\operatorname{Spec}A$ by a nonempty open subscheme,
the resulting bundle $E_A$ is geometrically stable on every fibre.
Choose a closed point $a\in\operatorname{Spec}A$. Since $K$ is
algebraically closed, its residue field is $K$. Restricting the
descended bundle and the two isomorphisms to $X_a\simeq X$ gives the
required bundle on $X$. 
The Frobenius trivialization specializes
because $F_Y^t h=hF_{Y'}^t$ for every morphism $h:Y'\to Y$ in
characteristic $p$. Thus the condition is independent of the
geometric representative of $[X]$.

For a family of curves $\pi:C\to S$, write
$C^{(t)}=C\times_{S,F_S^t}S$, and let
$F_{C/S}^{(t)}:C\to C^{(t)}$ and $\rho_t:C^{(t)}\to C$ be relative
Frobenius and the first projection. Then
$F_C^t=\rho_t\circ F_{C/S}^{(t)}$, so
$F_C^{t*}E=F_{C/S}^{(t)*}\rho_t^*E$. Although absolute Frobenius
need not be an $S$-morphism, its pullback on bundles commutes with
arbitrary base change, by the naturality just noted.

\subsection{The bundle stacks}

Let $\mathcal B_r:=\operatorname{Bun}_{\mathrm{SL}_r}$ be the stack
over $\mathcal M_g$ of triples $(C/S,E,\delta)$, where $C/S$ is a family of genus $g$ curves and the pair $(E,\delta)$ is an {\it oriented rank $r$ bundle} on $C$, i.e.\ a pair of a rank $r$ bundle $E$ on $C$ together with an isomorphism 
$\delta:\det E\xrightarrow{\sim}\shO_C$. 
Let
$\mathcal B_r^{\mathrm{ss}}$ and $\mathcal B_r^s$ denote its semistable and stable open substacks. These stacks are algebraic and locally of finite type: apply \cite[Thm.~1.0.1]{Wang2011} on an atlas of $\mathcal M_g$, and use openness of geometric (semi)stability \cite[Prop.~2.3.1]{Huybrechts-Lehn2010}. The curves are projective over an atlas (see the proof of Lemma \ref{lem:boundedness}).

Let $\mathcal T_r\subset\mathcal B_r$ be the full substack of triples $(C/S,E,\delta)$ obtained by pullback from the base $S$. 
Since $\pi_*\shO_C=\shO_S$ universally, pullback is fully faithful and $\mathcal T_r\simeq\mathcal M_g\times B\mathrm{SL}_r$.

\begin{lem}\label{lem:trivial-closed}
The morphism $\mathcal T_r\hookrightarrow\mathcal B_r^{\mathrm{ss}}$ is a
closed immersion of finite presentation.
\end{lem}

\begin{proof}
For a family $(C/T,W,\delta)$, the locus where $W$ is pulled back
from $T$ is represented by an immersion $P\to T$ of finite
presentation, by
\cite[\href{https://stacks.math.columbia.edu/tag/0BDP}{0BDP}]{stacks-project}.
Full faithfulness descends the orientation and identifies $P$ with
$T\times_{\mathcal B_r^{\mathrm{ss}}}\mathcal T_r$.

For a semistable degree-zero bundle $V$ on a geometric fibre, any
nonzero section generates a saturated line subbundle $\shO(D)$
with $D$ effective; semistability forces $D=0$. Hence the evaluation map
$H^0(V)\to V_x$ is injective
at any closed point $x$ of the fiber, giving $h^0(V)\leq r$, with
equality precisely when $V$ is trivial. Consequently the image of
$P$ is the closed locus $h^0(C_{\bar t},W_{\bar t})\geq r$ by
semicontinuity
\cite[\href{https://stacks.math.columbia.edu/tag/0BDN}{0BDN}]{stacks-project}.
An immersion with closed image is a closed
immersion
\cite[\href{https://stacks.math.columbia.edu/tag/01IQ}{01IQ}]{stacks-project}.
\end{proof}

\begin{defn}\label{def:ft-stack}
We define a morphism $\Phi_t\colon \mathcal B_{r}^s\to\mathcal B_r$ over $\mathcal M_g$ to be 
$\Phi_t(C/S,E,\delta):=(C/S,F_C^{t*}E,F_C^{t*}\delta)$, 
and define
\[
\mathcal F_{r,t}
:=\mathcal B_r^s\mathop{\times}_{\mathcal B_r,\Phi_t}\mathcal T_r.
\]
Thus $\mathcal F_{r,t}$ parametrizes stable oriented bundles whose
$t$-fold Frobenius pullback is trivial fppf-locally on the base.
\end{defn}

Full faithfulness of the inclusion $\mathcal T_r\subset\mathcal B_r$ makes $\mathcal F_{r,t}$ a full substack of
$\mathcal B_r^s$; a Frobenius trivialization is not retained as
additional data; Over a fixed geometric curve $X$, the  isomorphism
classes of oriented bundles $(E,\delta)$ on $X$ with $(X,E,\delta)\in\mathcal F_{r,t}$ are $S_0(X,r,t)$. Indeed, any two orientations differ by a
scalar, and that scalar has an $r$-th root over an algebraically
closed field.

\subsection{Relative generation and boundedness}\label{subsec:constructible}

The goal of this subsection is to prove Theorem \ref{thm-int:general-stack}.

\begin{lem}\label{lem:relative-generation}
Let $\pi:C\to S$ be a smooth proper family of geometrically
connected curves of genus $g\geq2$, and let $E$ be a rank $r$
bundle whose geometric fibres are semistable of degree zero. Set $G\coloneqq
E\otimes\omega_{C/S}^{\otimes2}$.
Then $\mathcal H_E\coloneqq\pi_*G$ is
locally free of rank $N=3r(g-1)$ and commutes with arbitrary base
change. The evaluation map $\pi^*\pi_*G\to G$ is surjective, so, Zariski
locally on $S$, a basis of
$\mathcal H_E$ gives a quotient
$(\omega_{C/S}^{-2})^{\oplus N}\twoheadrightarrow E$.
\end{lem}

\begin{proof}
On a geometric fibre $X$, for $D=0$ or a point $x$, Serre duality
gives
\[
H^1(X,G_X(-D))^\vee
=\operatorname{Hom}(E_X,\omega_X^{-1}(D))=0.
\]
Indeed, a nonzero image would be a rank-one quotient of $E_X$ of
nonnegative degree, contained in a line bundle of negative degree.
The case $D=x$ gives fibrewise global generation: the exact sequence 
$
0\to G_X(-x)\to G_X
\to i_{x*}i_x^*G_X\to 0
$
yields $H^0(X,G_X)\twoheadrightarrow i_x^*G_X$, and the case $D=0$ gives
$h^0(X,G_X)=3r(g-1)$ by Riemann--Roch.
The complex $R\pi_*G$ is perfect
and commutes with arbitrary base change; its geometric fibres are
concentrated in degree zero of rank $N$. Thus it is
$\mathcal H_E[0]$ with the asserted properties
\cite[\href{https://stacks.math.columbia.edu/tag/0B91}{0B91},
\href{https://stacks.math.columbia.edu/tag/0BDK}{0BDK}]{stacks-project}.
Fibrewise generation and Nakayama's lemma give surjectivity of
the evaluation map.
\end{proof}

\begin{lem}\label{lem:boundedness}
The stacks $\mathcal B_r^{\mathrm{ss}}$ and $\mathcal B_r^s$ are
of finite type over $k$.
\end{lem}
\begin{proof}
Choose a finite-type smooth atlas $S\to\mathcal M_g$ with curve
$\pi:C\to S$, and let $\mathcal V$ be the stack of semistable
rank-$r$, degree-zero bundles on $C/S$, without orientation.
Put $L:=\omega_{C/S}^{\otimes3}$. Its geometric fibres have degree
$6g-6\geq2g+1$, hence are very ample
\cite[\href{https://stacks.math.columbia.edu/tag/0H2V}{0H2V}]{stacks-project}.
They have vanishing $H^1$ and $h^0=5g-5$, so cohomology and base
change give a locally free $\pi_*L$ and surjective evaluation
$\pi^*\pi_*L\twoheadrightarrow L$.
The resulting map $C\to\PP_S(\pi_*L)$ is a closed immersion:
it is proper and fibrewise a closed immersion, hence finite, and
Nakayama's lemma makes its map of structure sheaves surjective.
This supplies the required projective embedding over $S$.

With $N:=3r(g-1)$, form the projective relative Quot scheme
$Q=\operatorname{Quot}_{C/S}^{P}((\omega_{C/S}^{-2})^{\oplus N})$,
using $L$ and $P(m)=6r(g-1)m+r(1-g)$. Let $Q^{\mathrm{ss}}$ be
the open locus where the universal quotient $\mathcal E$ is
locally free and geometrically semistable. The polynomial forces
rank $r$ and degree zero. On this locus, Lemma \ref{lem:relative-generation} makes
$\mathcal H_{\sE}={\pi|_{Q^\mathrm{ss}}}_*(\mathcal E\otimes\omega^{\otimes2}_{C_{Q^\mathrm{ss}}/Q^\mathrm{ss}})$ locally
free of rank $N$, compatibly with base change. Let
$U\subset Q^{\mathrm{ss}}$ be the open locus where the map
$\psi:\shO_{Q^{\mathrm{ss}}}^{\oplus N}\to\mathcal H_{\sE}$ adjoint to the twisted
universal quotient is an isomorphism.

Let $\mathcal V$ denote
the stack over $S$ whose groupoid $\mathcal V(T)$, for an $S$-scheme
$T$, consists of rank-$r$ vector bundles $E$ on $C_T$ such that
$E|_{C_{\bar t}}$ is semistable of degree zero for every geometric
point $\bar t\to T$; morphisms are bundle isomorphisms.
For every family $E$ over $T\to S$, evaluation and adjunction
identify
$
U\times_{\mathcal V}T
\simeq\underline{\operatorname{Isom}}_T
(\shO_T^{\oplus N},\mathcal H_E).
$
Thus $U\to\mathcal V$ is a $\GL_N$-torsor. Since $S$ is noetherian, the open subscheme
$U$ of the projective $S$-scheme $Q$ is of finite type, and so is
$\mathcal V\simeq[U/\GL_N]$; compare
\cite[Lem.~4.1.9--4.1.11]{Wang2011}.
Finally, adding an orientation is affine of finite presentation
by \cite[Lem.~3.2.1]{Wang2011}, applied to
$B\mathrm{SL}_r\to B\mathrm{GL}_r$, whose fibres are forms of
$\mathrm{GL}_r/\mathrm{SL}_r\simeq\mathbb G_m$.
The identity
\[
\mathcal B_r^{\mathrm{ss}}\times_{\mathcal M_g}S
\simeq
\mathcal V\times_{\operatorname{Bun}_r(C/S)}
\operatorname{Bun}_{\mathrm{SL}_r}(C/S)
\]
 proves finite type for
$\mathcal B_r^{\mathrm{ss}}$, and hence for its stable open
substack.
\end{proof}


\begin{proof}[Proof of Theorem \ref{thm-int:general-stack}]
Suppose that $g\ge 2$ and $r,t\ge 1$. 
The condition that $F_C^{t*}E$ have semistable geometric fibres
is open. On this open substack, $\mathcal F_{r,t}$ is the inverse
image of the closed immersion in Lemma~\ref{lem:trivial-closed}.
Lemma~\ref{lem:boundedness} therefore proves that 
the stack
$\mathcal F_{r,t}$ is algebraic of finite type and locally closed
in $\mathcal B_r^s$. 
If $F_C^{t*}E\simeq\pi^*W$, then
$F_C^{(t+1)*}E\simeq\pi^*F_S^*W$, giving the inclusions.
On $\mathcal F_{r,t+1}$, the bundle $F_C^{t*}E$ is geometrically
semistable: a positive-degree destabilizing subbundle would
remain destabilizing after Frobenius pullback, contradicting
triviality. Each inclusion is therefore again the inverse image
of Lemma~\ref{lem:trivial-closed}, and  
the natural inclusions
$\mathcal F_{r,t}\hookrightarrow\mathcal F_{r,t+1}$ are closed immersions. 
Chevalley's theorem on
finite-type smooth presentations gives constructibility of the
images
\cite[\href{https://stacks.math.columbia.edu/tag/054K}{054K}]{stacks-project}.
\end{proof}

\section{Rank two in characteristic two}\label{sec:char2-closedness}

Throughout this section, $k$ is algebraically closed of characteristic
two, and $X/k$ is a smooth projective connected curve of genus
$g\geq2$. On a fixed curve we write $F=F_X$ for absolute
Frobenius; in families we use relative Frobenius and retain its source
and target twists. All torsors and their cohomology are for the fppf topology.

\subsection{Exact differentials and descent along torsors}\label{subsec:B_X}

Define the line bundle $B_X$ by the exact sequence
\begin{equation}\label{eq:B_X}
0\longrightarrow\shO_X\longrightarrow F_*\shO_X
 \longrightarrow B_X\longrightarrow0.
\end{equation}
The differential $d\colon\shO_X\to\omega_X$ identifies $B_X$ with the locally exact differentials
in $F_*\omega_X$. If $\mathscr C:F_*\omega_X\to\omega_X$
denotes the Cartier operator, the pairing
$\bar f\otimes\bar g\mapsto\mathscr C(f\,dg)$ identifies
$B_X^{\otimes2}$ with $\omega_X$: it is independent of the
representatives modulo squares, and locally, in a $p$-basis $z$
it sends $\bar z\otimes\bar z$ to $dz$. Thus
$\deg B_X=g-1$. Write $a(X)=h^0(X,B_X)$ for the $a$-number;
it vanishes precisely when $X$ is ordinary. For details, see
\cite[\S4.1]{Ray82}.

We use descent along torsors in the following form. Let $S$ be an affine
$k$-group scheme. If $P\to U$
is an $S$-torsor, equivariant objects on $P$ descend to $U$;
in particular an affine scheme or $k$-group scheme $V$ with $S$-action gives
$P\times^S V$. This construction is functorial. See
\cite[Ch.~4, \S4.4, Thm.~4.46]{VistoliDescent2005} for details.
In particular, it also defines the associated objects over $BS$ along the
universal
$S$-torsor $\Spec k\to BS$.

For a vector bundle $E$, let $\G_{a,E}$ be its additive group,
whose sections over $f:U\to X$ are $\Gamma(U,f^*E)$.
The relative Frobenius on $\G_{a,E}$ gives
$\alpha_E:=\Ker(\G_{a,E}\to\G_{a,F_X^*E})$.
These constructions already exist for the universal vector bundle on
$B\mathrm{GL}_n$, or the universal oriented bundle on $B\SL_n$.
In rank one the group schemes $\G_{a}\times^{\G_m}\Spec k$ and $\alpha_{2}\times^{\G_m}\Spec k$ over $B\G_m$ are obtained by descent
from the scalar actions on $\G_a$ and $\alpha_2$ respectively. For a line bundle $L$ on $X$, pullback along
the associated classifying map $X\to B\G_m$ gives a short exact sequence for group schemes over $X$:
\begin{equation}\label{eq:alpha_L}
0\longrightarrow\alpha_L\longrightarrow\G_{a,L}
 \xrightarrow{\,u\mapsto u^2\,}\G_{a,L^{\otimes2}}
 \longrightarrow0.
\end{equation}
For $\varepsilon:X_{\mathrm{fppf}}\to X_{\mathrm{Zar}}$, reducedness of $X$
gives $\varepsilon_*\alpha_L=0$, while affine vanishing for
quasi-coherent cohomology gives
$R^1\varepsilon_*\G_{a,L}=0$
\cite[\href{https://stacks.math.columbia.edu/tag/03DW}{03DW}]{stacks-project}. The projection-formula sequence
$0\to L\to F_*L^{\otimes2}\to B_X\otimes L\to0$ therefore
identifies $R^1\varepsilon_*\alpha_L$ with $B_X\otimes L$.
The 5-term sequence of the Leray spectral sequence yields the natural identification
\begin{equation}\label{eq:H^1 alpha_L}
H^1_{\fppf}(X,\alpha_L)\simeq H^0(X,B_X\otimes L).
\end{equation}
It is $k$-linear when scalar multiplication on torsor classes means
pushout and $F_*L^{\otimes2}$ has its Frobenius-twisted module
structure.

\subsection{Split Frobenius pullback}

The goal of this subsection is to prove: 

\begin{prop}\label{prop:split}
Let $N\in\Pic^0(X)$. A stable rank-two bundle $G$ with
$\det G\simeq\shO_X$ and $F^*G\simeq N\oplus N^{-1}$
exists if and only if
\[
h^0(B_X\otimes N)\geq
\begin{cases}
1,&N^{\otimes2}\not\simeq\shO_X,\\
2,&N^{\otimes2}\simeq\shO_X.
\end{cases}
\]
\end{prop}

Fix $N\in\Pic^0(X)$. Choose $N_0\in\Pic^0(X)$ with $N_0^{\otimes 2}\simeq N$, using the divisibility of the group $\Pic^0(X)$. We set $E_0:=N_0\oplus N_0^{-1}$ and $E:=F^*E_0=N\oplus N^{-1}$. We define the $X$-group scheme $K$ to be
\begin{equation}\label{eq:grp sch K}
K:=\Ker(F^*\colon\SL(E_0)\longrightarrow\SL(E)).
\end{equation}

The oriented frame torsors of $E_0$ and $E$ are respectively
$(\SL(E_0),\SL_2)$- and $(\SL(E),\SL_2)$-bitorsors. They identify
$B_X\SL(E_0)$ and $B_X\SL(E)$ with $B_X\SL_2$, compatibly
with Frobenius pullback. Since relative Frobenius on $\SL(E_0)$ is fppf,
$B_XK\simeq B_X\SL(E_0)\times_{B_X\SL(E)}X$, where the last arrow $X\to B_X\SL(E)$ corresponds to the oriented bundle $E$. Thus $B_XK$ classifies oriented bundles
$G$ with an orientation-preserving isomorphism $F^*G\simeq E$.
For a $K$-torsor $P$, the corresponding bundle $G$ is given by $G:=P\times^K E_0$. Note that the resulting bundle $G$ is semistable. Indeed, any rank-one subbundle $L$ of $G$ yields a rank-one subbundle $F^*L$ of $F^*G\simeq N\oplus N^{-1}$. Hence, as $N\oplus N^{-1}$ is semistable of slope $0$, we have $\deg(F^*L)=2\deg(L)\le \mu(N\oplus N^{-1})=0$, hence $\deg (L)\le 0=\mu(G)$. This shows the semistablity of $G$. 
On the other hand, an isomorphism $\varphi\colon F^*G\simeq N\oplus N^{-1}$ in Proposition \ref{prop:split} can always be made
orientation-preserving by rescaling one target summand: if $\lambda=\det(\varphi)\in k^\times$, then $\left(\begin{smallmatrix}\lambda^{-1}&0\\0&1\end{smallmatrix}\right)\circ\varphi$ is orientation-preserving.

\begin{lem}\label{lem:SL(E_0)}
We have the commutative diagram of $X$-group schemes with central exact rows:
\[
\xymatrix{
1\ar[r]&\mu_{2,X}\ar[r]\ar@{=}[d]&K\ar[r]\ar@{^{(}->}[d]&\alpha_E\ar[r]\ar@{^{(}->}[d]&1\\
1\ar[r]&\mu_{2,X}\ar[r]& \SL(E_0)\ar[r]& \PGL(E_0)\ar[r]&1.
}
\] 
\end{lem}

\begin{proof}
Milne \cite[Example 16.37,
p.~338]{MilneAG2022} gives the central sequence
\[
1\longrightarrow\mu_2\longrightarrow \SL_{2(1)}
 \xrightarrow{~q~}\alpha_2\times\alpha_2\longrightarrow1,
\qquad
q\begin{pmatrix}a&b\\c&d\end{pmatrix}=(ab,cd).
\]
Projectivization embeds $\alpha_2\times\alpha_2$ into $\PGL_2=\SL_2/\mu_2$: 
\[
j:\alpha_2\times\alpha_2\hookrightarrow\PGL_2,\qquad
(x,y)\longmapsto
\left[\begin{pmatrix}1&x\\y&1+xy\end{pmatrix}\right],
\qquad x^2=y^2=0.
\]
with inverse image
$\SL_{2(1)}=\SL_2\times_{\PGL_2,j}(\alpha_2\times\alpha_2)$ in $\SL_2$. Conjugation makes these constructions
$\SL_2$-equivariant, so descent gives the following commutative diagram of central extensions of group schemes over $B\SL_2$:
{\small
\begin{equation*}
\xymatrix{
1\ar[r]&\mu_{2,B\SL_2}\ar[r]\ar@{=}[d]&\mathscr K\ar[r]\ar@{^{(}->}[d]&\mathscr Q\ar[r]\ar@{^{(}->}[d]&1\\
1\ar[r]&\mu_{2,B\SL_2}\ar[r]&\mathscr H\ar[r]&\mathscr J\ar[r]&1,
}
\end{equation*}
}
where $\mathscr K$ (respectively $\mathscr Q$; $\mathscr H$; $\mathscr J$) is the group scheme over $B\SL_2$ associated to $\SL_{2(1)}$ (respectively $\alpha_2\times\alpha_2$; $\SL_2$; $\PGL_2$) with
conjugation action.

Let $e_0:X\to B\SL_2$ be the classifying map for the oriented bundle $E_0$. 
Note that 
$\SL(E_0)=e_0^*\mathscr H$, $\SL(E)=F^*\SL(E_0)$ and $\PGL(E_0)=e_0^*\mathscr J$. Pulling back along $e_0$ the preceding commutative diagram 
then reduces the problem to showing that there exists a natural isomorphism $Q:=e_0^*\mathscr Q\simeq\alpha_E$.
A direct computation shows that
\[
q(hgh^{-1})=h^{(2)}q(g)
\]
for $h\in\mathrm{SL}_2$ and $g\in\mathrm{SL}_{2(1)}$, where $h^{(2)}$ is
obtained by squaring the entries of $h$. Thus descent along the oriented frame
torsor of $E_0$ identifies $Q$ canonically with $\alpha_{F^*E_0}=\alpha_E$.
\end{proof}

\begin{lem}\label{lem:lift to K-torsor}
Every $\alpha_E$-torsor $T\to X$ lifts to a $K$-torsor over $X$.  
\end{lem}

\begin{proof}
The equivalence
$BK=B\SL(E_0)\times_{B\PGL(E_0)}B\alpha_E$ reduces this to lifting $j_*T$ from
$\PGL(E_0)$ to $\SL(E_0)$, where $j\colon \alpha_E\hookrightarrow \PGL(E_0)$ is the right vertical arrow in the diagram of Lemma \ref{lem:SL(E_0)}. The obstruction for lifting
a $\PGL(E_0)$-torsor $P$ on $X$ is given by the $\mu_2$-gerbe $\delta(P)\coloneqq X\times_{B\PGL(E_0)}B\SL(E_0)\in
H_{\rm fppf}^2(X,\mu_2)$. By \cite[proofs of Thm.~5 and Thm.~6]{Heinloth2010}, the locus
$\Bun_{\PGL(E_0)}^0$ where this obstruction vanishes on geometric fibers is open and
closed in $\Bun_{\PGL(E_0)}$. It is the connected component containing the trivial $\PGL(E_0)$-torsor.
Let $s$ be the coordinate on $\A^1_k$. Now consider the 1-morphism
$f\colon\A_k^1\to \Bun_{\PGL(E_0)}$ corresponding to the pushout of $T$
along $j\circ m_s$, where  $m_s(u,v)=(su,sv)$ for $(u,v)\in \alpha_E$. The resulting
$\PGL(E_0)$-torsor specializes to the trivial torsor $f(0)$ at $s=0$ and to
$f(1)=j_*T$ at $s=1$. 
Since $\A_k^1$ is connected, we have $\delta(j_*T)=\delta(f(1))=\delta(f(0))=0$. Hence $j_*T$ lifts to
an $\SL(E_0)$-torsor, as required.
\end{proof}


\begin{proof}[Proof of Proposition \ref{prop:split}]
Fix an $\alpha_E$-torsor $T\to X$, a lift to a $K$-torsor $P\to X$, which exists by Lemma \ref{lem:lift to K-torsor}, and the associated oriented semistable bundle $G=P\times^{K}E_0$ together with an orientation-preserving isomorphism $F^*G\simeq E$. We need to investigate under what conditions $G$ is stable, i.e.\ under what conditions $G$ admits no line subbundle of degree zero. Recall that $G$ is semistable of slope $\mu(G)=0$. 
Line subbundles are parametrized by projective bundles. Consider the relative projective Frobenius 
\[
\varphi_G:\mathbb P(G)\longrightarrow\mathbb P(E). 
\]
For any degree-zero line subbundle $L$ of $E$, we define $R_L$ to be the fiber product
{\small
\[
\xymatrix{
R_L\ar@{}[rd]|{\square}\ar[r]\ar[d]&\mathbb P(G)\ar[d]^{\varphi_G}\\
X\ar[r]_-L&\mathbb P(E).
}
\]
}
Note that $G$ is stable if and only if the map $R_L\to X$ has no section for any such $L\subset E$.

The relative projective Frobenius $\varphi_0:\mathbb P(E_0)\longrightarrow\mathbb P(E)$
is $K$-invariant with respect to the natural action of $K$ on $\mathbb P(E_0)$. The central subgroup $\mu_{2,X}$ acts on $E_0$ by
scalars, hence trivially on $\mathbb P(E_0)$. Therefore, $\mathbb P(E_0)$ admits an action of $\alpha_E$, and the morphism $\varphi_0$ is $\alpha_E$-invariant. 
Twisting $\varphi_0$ by $T$ gives
$\varphi_G\colon\mathbb P(G)\to\mathbb P(E)$. 
Here, note that the commutativity of the diagram
{\small
\[
\xymatrix{
&B_XK\ar[r]\ar[d]&B_X\SL(E_0)\ar[d]\\
X\ar@/^16mm/[urr]^G\ar@/_9mm/[rr]_{\mathbb P(G)}\ar[r]_-T\ar[ur]^{P}&B_X\alpha_E\ar@{}[ur]|{\square}\ar[r]&B_X\PGL(E_0)
}
\]
}
gives the natural identification $\mathbb P(G)\simeq T\times^{\alpha_E}\mathbb P(E_0)$. 
For a degree-zero line subbundle $L\subset E$, set 
$R_L^0:=\varphi_0^{-1}(L)$. This is a scheme parametrizing line subbundles
$A\subset E_0$ such that $F^*A=L$.  We have the natural identification
\begin{equation}\label{eq:R_L}
R_L=T\times^{\alpha_E}R_L^0.
\end{equation}

Write $q_L:\alpha_E\to\alpha_{E/L}$ for the natural quotient map. 
Fppf-locally choose a root $A_0\subset E_0$ of $L$, put $B_0:=E_0/A_0$ and
suppose $E_0\simeq A_0\oplus B_0$. The orientation $\operatorname{det}E_0\simeq\mathcal O_X$ identifies
$\underline{\operatorname{Hom}}(A_0,B_0)\simeq B_0^{\otimes2}\simeq E/L$. Now
consider any local section 
$A\subset E_0$ with $F^*A=L$. The projection $A\to A_0$ must be an
isomorphism, as its $F$-pullback is an isomorphism. Therefore, such a section is
identified with a map $f\colon A_0\to B_0$ with $f^{\otimes 2}=0$. 
This gives a local identification $\alpha_{E/L}\simeq R_L^0$ sending $f$ to $\Gamma_f$. 
We claim that, under this identification, the natural action of
$\alpha_E$ on $R_L^0$ is given by translation through $q_L$. Indeed, choosing
an oriented local frame of $E_0$ compatible with the above decomposition, an
element $(x,y)\in\alpha_E$ acts on $\P(E_0)$ via the matrix
\[
\begin{pmatrix}1&x\\y&1+xy\end{pmatrix}
\]
by Lemma \ref{lem:SL(E_0)}. It therefore sends $\Gamma_f$ to $\Gamma_{f'}$, where
\[
f'=\frac{y+(1+xy)f}{1+xf}=f+y,
\]
since $x^2=y^2=f^2=0$. As $q_L(x,y)=y$ in these coordinates, the claim follows.
In particular, $\alpha_L$ acts trivially on $R_L^0$. Hence the global
$\alpha_E$-action on $R_L^0$ factors uniquely through
$\alpha_E/\alpha_L\simeq\alpha_{E/L}$. Since the resulting action is
fppf-locally identified with the translation action of $\alpha_{E/L}$ on
itself, it makes $R_L^0$ an $\alpha_{E/L}$-torsor. 
Via \eqref{eq:R_L}, this endows $R_L$ with a structure of $\alpha_{E/L}$-torsor, and we have  
\begin{equation}\label{eq:R_L decomp}
R_{L}\simeq (q_L)_*T\mathbin{+}R_L^0,
\end{equation}
where $+$ denotes the contracted sum of $\alpha_{E/L}$-torsors. 
Here, the last identification is induced by pushing $T\times R_L^0$ out by
$(u,v)\mapsto q_L(u)+v$. 
Consequently, $G$ is stable if and only if for any degree-zero line subbundle $L$ of $E$, we have
\[
(q_L)_*[T]\neq[R_L^0].
\]

Set $W_\pm:=H^1_{\fppf}(X,\alpha_{N^{\pm1}})$. The identification \eqref{eq:H^1 alpha_L}, Serre duality, $B_X^{\otimes2}\simeq\omega_X$, and
Riemann--Roch give
$\dim W_+=\dim W_-=h^0(B_X\otimes N)$.
If $N^{\otimes 2}\not\simeq\shO_X$, the only degree-zero line subbundles in
$E=N\oplus N^{-1}$ are its summands. The corresponding torsors $R^0_{N^{\pm 1}}$ have
sections $N_0$ and $N_0^{-1}$, respectively, and the quotient maps $q_{N^{\pm 1}}$
are the second and first projections. Thus, the class $[T]=(b,c)\in W_+\oplus W_-$ gives stable $G$ exactly when
$b,c\ne0$. This proves the case when $N^{\otimes 2}\not\simeq\mathcal O_X$.

Suppose $N^{\otimes 2}\simeq\shO_X$, and fix a trivialization to identify
$E\simeq N\oplus N$. Put $W:=H^1_{\fppf}(X,\alpha_N)$ and
$h:=\dim W$. Every degree-zero line subbundle in $E$ is isomorphic to
$N$. Since $\operatorname{Hom}(N,N)=k$, they are parametrized by $\mathbb P^1(k)$. For
$L_\lambda=(1:\lambda)$, identify $E/L_\lambda$ with $N$ by
$(u,v)\mapsto\lambda u+v$. The homomorphism $q_{\lambda}$ and its
effect on a torsor class $[T]=(b,c)\in W\oplus W$ are then
\[
q_\lambda(u,v)=\lambda u+v,\qquad
(q_\lambda)_*[T]=\lambda b+c.
\]
For $L_\infty=(0:1)$, the quotient is the first projection, giving
$(q_\infty)_*[T]=b$. Note also that $[R^0_{L_{\infty}}]=0$, since $L_{\infty}$ corresponds to the first direct summand of $E\simeq N\oplus N$, which lifts to the first direct summand of $E_0\simeq N_0\oplus N_0$. 

The torsor $R_{L_\lambda}^0$ parametrizes graphs of maps
$z:N_0\to N_0^{-1}$ with $z^2=\lambda$.
Such maps are sections of $N^{-1}\simeq N$.
Hence its class is $\partial(\lambda)$, for the boundary
$\partial:k=H^0(X,N^{\otimes 2})\to H^1(X,\alpha_N)$ arising from $0\to\alpha_N\to
\G_{a,N}\to \G_{a,N^{\otimes 2}}\to0$. Write
$\rho=\partial(1)$. Scalar pushout gives
$\partial(t^2)=t\rho$, and therefore
\[
[R_{L_{t^2}}]=t^2b+c+t\rho,\qquad
[R_{L_\infty}]=(q_L)_*[T]=b.
\]
If $h=0$, $[R_{L_{\infty}}]=0$. If $h=1$, the same holds
when $b=0$; otherwise write $c=\gamma b$ and $\rho=rb$.
A root of $t^2+rt+\gamma=0$ gives $[R_{L_{t^2}}]=0$, so
there are no stable lifts. If $h\geq2$, choose $b\ne0$ with
$\rho\in kb$, and choose $c\notin kb$. Then
$t^2b+c+t\rho\ne0$ for every $t$, and $b\ne0$ excludes
the infinite line. Every $K$-lift is stable. Since $B_XK$
includes all bundles in the statement, this proves both directions.
\end{proof}

\subsection{The nonordinary locus}\label{subsec:nonordinary}

The goal of this subsection is to prove the following: 

\begin{prop}\label{prop:nonordinary}
If $X$ is nonordinary of genus $g\geq2$, there is a stable
rank-two bundle $E$ on $X$ with $\det E\simeq\shO_X$
and $F_X^{2*}E\simeq\shO_X^{\oplus2}$.
\end{prop}

If $a(X)=h^0(X,B_X)\ge 2$, by Proposition \ref{prop:split} with $N=\mathcal O_X$, there is a stable rank-two bundle $G$ with $\det G\simeq\mathcal O_X$ and $F_X^*G\simeq\mathcal O_X^{\oplus 2}$. Hence, we are reduced to the case of
\begin{equation}\label{eq:a-number=1}
a(X)=1.
\end{equation}
Let $F_k$ denote the absolute Frobenius on $\operatorname{Spec}k$. Put
$X_0:=X$ and, successively,
$X_i:=X_{i-1}\times_{\operatorname{Spec}k,F_k^{-1}}
\operatorname{Spec}k$ for $i=1,2$.
The first projection $\tau_i\colon X_i\to X_{i-1}$ is an isomorphism of
schemes. Under the canonical
identification $X_i^{(1)}=X_{i-1}$, the relative Frobenius $F_{X_i/k}\colon X_i\to X_{i-1}$ is a finite
flat degree-two map satisfying 
$F_{X_i/k}=\tau_i\circ F_{X_{i}}$. 
Write 
\[
\mathscr C_i\colon H^0(X_i,\Omega^1_{X_i/k})\longrightarrow H^0(X_i,\Omega^1_{X_i/k})
\] 
for the Cartier operator. By assumption \eqref{eq:a-number=1}, we have $\mathscr C_i\neq 0$. 

We can choose a nonzero form $s_0\in \operatorname{Im}(\mathscr C_0)$ with $\mathscr C_0(s_0)=0$ or
$\mathscr C_0(s_0)=s_0$. Indeed, on the image $\operatorname{Im}(\mathscr C_0)\neq 0$, the operator $\mathscr C_0$ either has a nonzero kernel or is bijective; in the latter
case Drinfeld's Lemma supplies a nonzero fixed vector. Set $s_1:=\tau_1^*s_0$. Then $s_1\in\operatorname{Im}(\mathscr C_1)$ satisfies the same
condition as $s_0$, with $\mathscr C_1$ in place of
$\mathscr C_0$. 
View $\shO_X$ inside $(F_{X_1/k})_*\shO_{X_1}$, and let
$d_1:(F_{X_1/k})_*\shO_{X_1}\to(F_{X_1/k})_*\Omega^1_{X_1/k}$ be the
$\shO_X$-linear derivative, with kernel $\shO_X$.
We use the additive or logarithmic Cartier descriptions of $\alpha_2$ or $\mu_2$-torsors
from \cite[III, \S4, Prop.~4.14 and Rmk.~4.15]{MilneEtale1980}.
In the additive case, define
$\mathcal A:=d_1^{-1}(\shO_Xs_1)$. It is a subalgebra, and the
additive Cartier sequence gives
\[
0\longrightarrow\shO_X\longrightarrow\mathcal A
\xrightarrow{\,d_1/s_1\,}\shO_X\longrightarrow0.
\]
Locally $\mathcal A=\shO_X[u]$, where $d_1u=s_1$ and
$u^2\in\shO_X$; this is the algebra of the associated
$\alpha_2$-torsor.
In the multiplicative case, let
$\mathcal M_s:=\Ker(d_1-s_1\cdot)$ and
$\mathcal A:=\shO_X\oplus\mathcal M_s\subset
(F_{X_1/k})_*\shO_{X_1}$.
The logarithmic Cartier sequence makes $\mathcal M_s$ invertible
and its multiplication $\mathcal M_s^{\otimes2}\to\shO_X$ an
isomorphism: \'{e}tale locally it is generated by a unit $u$
with $d_1u/u=s_1$. This graded algebra defines the associated
$\mu_2$-torsor.

In both cases, consider the resulting $\Gamma:=\alpha_2$ or $\mu_2$-torsor over $X$:
\begin{equation}\label{eq:Y}
\pi\colon Y:=\operatorname{Spec}_X\mathcal A\longrightarrow X
\end{equation}
so that $\mathcal A=\pi_*\shO_Y$. 
The inclusion of
algebras gives $\nu:X_1\to Y$ with $\pi\circ\nu=F_{X_1/k}$.
Since $\mathcal A$ is a rank-two subalgebra of
$(F_{X_1/k})_*\shO_{X_1}$, the curve $Y$ is integral and has function field
$k(X_1)$. The finite birational map $\nu$ is its normalization and is a universal homeomorphism.
The descriptions above also yields 
$\det\mathcal A=\shO_X$ in the additive case and $\det\mathcal A=\mathcal M_s$ in the
multiplicative case. Thus $(\det\mathcal A)^{\otimes2}\simeq\shO_X$, and
Riemann--Roch gives $\chi(Y,\shO_Y)=\chi(X,\mathcal A)=2(1-g)$,
so $p_a(Y)=2g-1$.

Here $\Pic^0$ denotes the identity component of the Picard scheme.
Set
\[
U:=\Ker(\nu^*:\Pic^0_{Y/k}\to\Pic^0_{X_1/k})_{\mathrm{red}}^0.
\]
For our projective integral curves the Picard schemes are smooth
and have dimension equal to the arithmetic genus, by
\cite[Cor.~5.13 and Prop.~5.19]{Kleiman2005}.
By \cite[\S9.2, Prop. 9]{BLR90}, the universal homeomorphism $\nu$ induces a surjection $\nu^*\colon\Pic^0_{Y/k}\twoheadrightarrow\Pic^0_{X_1/k}$ with connected unipotent kernel $\Ker(\nu^*)$.
Consequently $U$ is a smooth connected (affine) unipotent $k$-group scheme of dimension $\dim U=p_a(Y)-g=g-1$.

\begin{lem}\label{lem:norm}
For a finite locally free morphism $f\colon C\to D$ of degree $d\ge 1$ between proper integral curves over $k$, there exists a $k$-homomorphism $\Nm_f\colon\Pic^0_{C/k}\to\Pic^0_{D/k}$ between the identity components of the Picard schemes satisfying $\Nm_f\circ f^*=[d]$. Moreover, if $f$ is a universal homeomorphism, we also have $f^*\circ \Nm_f=[d]$. 
\end{lem}

\begin{proof}
For $L\in\Pic(C)$, set $\Nm_f(L):=\det(f_*L)\otimes
\det(f_*\mathcal{O}_C)^{-1}$.
This agrees with the norm map constructed in
\cite[\href{https://stacks.math.columbia.edu/tag/0B}{0BCY}, \href{https://stacks.math.columbia.edu/tag/0BD2}{0BD2}]{stacks-project}.
Indeed, if $L$ is given by transition functions
$(g_{ij})$ with respect to an open covering of $C$
induced by one of $D$, then $\Nm_f(L)$ is given by
the transition functions $(\det(m_{g_{ij}}))$,
where $m_{g_{ij}}$ denotes multiplication by $g_{ij}$
on $f_*\mathcal{O}_C$.

Since the formation of the norm map commutes with
arbitrary base change, it induces a homomorphism
between the relative Picard functors and hence a
$k$-homomorphism $\Nm_f\colon\Pic^0_{C/k}\to\Pic^0_{D/k}$. 
By the projection formula, for every line bundle
$M$ on $D$, we have $\Nm_f(f^*M)
\simeq
\det(f_*\mathcal{O}_C\otimes M)\otimes
\det(f_*\mathcal{O}_C)^{-1}
\simeq M^{\otimes d}$, hence $\Nm_f\circ f^*=[d]$.

Suppose now that $f$ is a universal homeomorphism.
Then the extension of function fields $k(C)/k(D)$
induced by $f$ is purely inseparable of degree $d$.
In particular, for every $h\in k(C)^\times$, we have $f^*\Nm_{k(C)/k(D)}(h)=h^d$. 
Since the norm map on the structure sheaves agrees
with the field norm at the generic points, it follows
that $f^*\det(m_{g_{ij}})=g_{ij}^d$.
Comparing the transition functions, we obtain $f^*\Nm_f(L)\simeq L^{\otimes d}$.
Since $\Pic^0_{C/k}$ is reduced, this implies that
$f^*\circ\Nm_f=[d]$.
\end{proof}

As $F_{X_1/k}^*=V_{\Pic^0_{X/k}}$ is the Verschiebung of the Jacobian \cite[Prop.~5.20 and Prop.~7.34]{EGM}, its kernel
$T:=\Ker(F_{X_1/k}^*:\Pic^0_{X/k}\to\Pic^0_{X_1/k})$ is finite. 
By Lemma \ref{lem:norm} applied to $f:=\pi$, we have $F^*_{X_1/k}\circ\Nm_{\pi}=\nu^*\circ\pi^*\circ\Nm_{\pi}=\nu^*\circ [2]=[2]\circ\nu^*$,
hence $\Nm_{\pi}$ maps $U$ to the finite $k$-group scheme $T$.  Since $U$ is reduced and connected, 
the image of $U$ must be the identity element. 
Thus, for any $L\in U(k)$, the rank-two bundle
\begin{equation}\label{eq:V_L}
V_L:=\pi_*L
\end{equation}
on $X$ has $2$-torsion determinant $\det V_L\simeq \det \pi_*\mathcal O_Y$; see \eqref{eq:Y}.

\begin{lem}\label{lem:map e}
For any $L\in U(k)$, the rank-two bundle $F_{X_1/k}^*V_L$ is a unipotent vector bundle on $X_1$. Moreover, 
there exists a $k$-morphism $e\colon U\to\mathbb{V}(H^1(X_1,\mathcal{O}_{X_1}))$ such that for any $L\in U(k)$, the image $e(L)\in H^1(X_1,\mathcal{O}_{X_1})$ coincides with the class of the unipotent bundle $F_{X_1/k}^*V_L$; in particular, $e(0)=0$. If we denote by $H:=\langle s_1\rangle^{\perp}\subset H^1(X_1,\mathcal{O}_{X_1})$ the subspace which is orthogonal to the one-dimensional subspace $\langle s_1\rangle$ of $H^0(X_1,\Omega^1_{X_1/k})$ with respect to the Serre duality, then the morphism $e$ factors through the hyperplane $\mathbb{V}(H)$ of $\mathbb{V}(H^1(X_1,\mathcal{O}_{X_1}))$. 
\end{lem}

Here, for any finite dimensional vector space $W$ over $k$, we denote by $\mathbb{V}(W)$ the associated affine space, i.e.\ $\mathbb{V}(W):=\Spec \operatorname{Sym}(W^{\vee})$. Note that for any $k$-scheme $T$, we have $\mathbb{V}(W)(T)=W\otimes_k\Gamma(T,\mathcal{O}_T)$. 

\begin{proof}
As $\Gamma$ is of height one, the $\Gamma$-torsor $Y\to X$ is trivialized by the pullback of $F_{X_1/k}$. Consider the resulting Cartesian square:
{\small
\begin{equation*}
\xymatrix{
X_1\times\Gamma\ar@{}[rd]|{\square}\ar[r]^-{\rho_1}\ar[d]_{{\rm pr}_{X_1}}&Y\ar[d]^{\pi}\\
X_1\ar[r]_{F_{X_1/k}}&X
}
\end{equation*}
}
Note that $\mathcal O_{X_1\times \Gamma}$ can be identified with $\shO_{X_1}[\epsilon]/(\epsilon^2)$, where $\epsilon$ is the standard coordinate $t$ or $t-1$ of $\Gamma=\alpha_2$ or $\mu_2$, respectively. 
Let $p\colon\Gamma\to\Spec k$ be the structure morphism. For any affine scheme $T$ over $k$, we have $\Pic(T)\simeq\Pic(T\times\Gamma)$,  hence an isomorphism $\Pic_{X_1\times\Gamma/k}\simeq p_*\Pic_{X_1\times\Gamma/\Gamma}$ of fppf sheaves on $\Spec k$. 
Thus, by \cite[Prop.\ 1.3(a),(b)]{LLR04}, we have:
\[
\Pic_{X_1\times\Gamma/k}\simeq
\Pic_{X_1/k}\times\mathbb{V}(\mathrm{Lie}(\Pic_{X_1/k}))\simeq\Pic_{X_1/k}\times\mathbb{V}(H^1(X_1,\mathcal{O}_{X_1})).
\]
As the composition $X_1=(X_1\times\Gamma)_{\rm red}\hookrightarrow X_1\times\Gamma\xrightarrow{\rho_1}Y$ is nothing but the normalization $\nu\colon X_1\to Y$, the pullback map $\rho_1^*\colon\Pic_{Y/k}\to\Pic_{X_1\times\Gamma/k}$ induces a $k$-morphism
\begin{equation*}
e\colon U\xrightarrow{~\rho_1^*|_U~}\Ker(\nu^*\colon\Pic_{X_1\times\Gamma/k}\to\Pic_{X_1/k})\simeq \mathbb{V}(H^1(X_1,\mathcal O_{X_1})).
\end{equation*}
For any line bundle $L'$ on $X_1\times\Gamma$ whose class belongs to $\operatorname{Lie}(\Pic_{X_1/k})=\Ker(\Pic_{X_1}(\Gamma)\to\Pic_{X_1}(k))$, the rank-two  bundle $({\rm pr}_{X_1})_*L'$ is unipotent and its class in $H^1(X_1,\mathcal{O}_{X_1})$ can be identified with the class of $L'$ via the natural isomorphism $\operatorname{Lie}(\Pic_{X_1/k})\simeq H^1(X_1,\mathcal{O}_{X_1})$; see \cite[Chap.\ IV, Prop.\ 5]{Nori82}.
Therefore, by base change, we have 
\[
e(L)=[({\rm pr}_{X_1})_*(\rho_1^*L)]=[F^*_{X_1/k}V_L]\in H^1(X_1,\mathcal O_{X_1})
\]
for any $L\in U(k)$. 

It remains to show the last assertion. As $U$ is reduced, it suffices to show that $e(U(k))$ is contained in the orthogonal subspace $\langle s_1\rangle^{\perp}$. For any $X$-scheme  $f\colon X'\to X$ and $\mathcal{O}_{X'}$-module $\mathcal F$, we denote by $\mathcal P^1_{X'/X}(\mathcal F):=\mathcal P^1_{\mathcal{O}_{X'}/f^{-1}\mathcal{O}_X}(\mathcal F)$ the 
module of principal parts of order $1$ of $\mathcal F$; see 
\cite[\href{https://stacks.math.columbia.edu/tag/0G3T}{0G3T}]{stacks-project}. If $f$ is affine and we denote by $\mathcal J$ the ideal sheaf associated with the diagonal embedding $\Delta\colon X'\hookrightarrow X'\times_X X'$, by \cite[\href{https://stacks.math.columbia.edu/tag/0H90}{0H90}]{stacks-project}, we have a natural identification of $\mathcal{O}_{X'}$-modules $\mathcal P^1_{X'/X}(\mathcal{F})\simeq ({\rm pr}_{1*}{\rm pr}_2^*\mathcal F)/\mathcal J^{2}({\rm pr}_{1*}{\rm pr}_2^*\mathcal F)$. 
Specifically, for the $\Gamma$-torsor $f=\pi\colon X'=Y\to X$, since $\mathcal J^2=0$, this yields 
\[
\mathcal P^1_{Y/X}(\mathcal{F})={\rm pr}_{1*}{\rm pr}_2^*\mathcal F\simeq \pi^*\pi_*\mathcal F. 
\]
Therefore, for $\mathcal F:=L\in U(k)$, by applying functoriality of the principal parts \cite[\href{https://stacks.math.columbia.edu/tag/0G3V}{0G3V} and \href{https://stacks.math.columbia.edu/tag/0G3W}{0G3W}]{stacks-project} to the $X$-morphism $\nu\colon X_1\to Y$ together with the natural map $L\to \nu_*\nu^*L\simeq\nu_*\mathcal O_{X_1}$, we have a commutative diagram with exact rows: 
\begin{equation}\label{eq:map e}
\xymatrix{
0\ar[r]&\mathcal O_{X_1}\ar[d]^{\simeq}\ar[r]&F^*_{X_1/k}V_L\ar[d]^{\simeq}\ar[r]&\mathcal{O}_{X_1}\ar[r]\ar[d]^{\simeq}\ar@{=}@/^9mm/[dd]&0\\
0\ar[r]&\nu^*(\Omega^1_{Y/X}\otimes L)\ar[d]\ar[r]&\nu^*\mathcal P^1_{Y/X}(L)\ar[d]\ar[r]&\nu^* L\ar[d]^{\simeq}\ar[r]&0\\
0\ar[r]&\Omega^1_{X_1/X}\ar[r]&\mathcal P^1_{X_1/X}(\mathcal{O}_{X_1})\ar[r]&\mathcal O_{X_1}\ar[r]\ar@/_6mm/[l]&0
}
\end{equation}
Note that the bottom exact sequence splits by the section 
\[
\mathcal{O}_{X_1}\to \mathcal P^1_{X_1/X}(\mathcal{O}_{X_1})={\rm pr}_{1*}\mathcal{O}_{X_1\times_X X_1}~;~a\mapsto a\otimes 1.
\]
Moreover, the composition of the left vertical arrows gives the differential map
\begin{equation}\label{eq:the differential map}
    \sO_{X_1}\simeq
    \nu^*\Omega^1_{Y/X}\xrightarrow{\ d_\nu\ }\Omega^1_{X_1/X}=\Omega^1_{X_1/k},
\end{equation}
where the first isomorphism sends $1\mapsto \nu^*\epsilon$. Identifying $\epsilon$
with a generator of $\Omega^1_{Y/X}\simeq\mathcal O_Y$, 
we claim
that $d_{\nu}(\nu^*\epsilon)=s_1$. 
To see
this,
let 
$\lambda\colon\nu^*\Omega^1_{Y/X}\to\Omega^1_{X_1/X}$ be
the $\sO_{X_1}$-linear map
sending $\nu^*\epsilon\mapsto s_1$. Since $\nu^*\Omega^1_{Y/X}$ is locally
generated by sections $\nu^*d_{Y/X}a$, where $a$ ranges over local sections of
$\sA=\pi_*\sO_Y$, it suffices to show $d_\nu=\lambda$ on these generators.
Let us show this for $\Gamma=\mu_2=\Spec(k[t]/(t^2-1))$ and
$\epsilon=t-1$, the additive case is analogous. In this case, the action map $\sA\to \sA\otimes_kk[\mu_2]$
is defined by $a\mapsto a\otimes 1+D(a)\otimes\epsilon$, where $\sA=\sO_X\oplus
\sM_s$ and $D(a_0+a_1)\coloneqq a_1$. As $d_1(a_0+a_1)=a_1s_1$, we have
$d_1(a)=D(a)s_1$. Now the torsor isomorphism
$Y\times_XY\cong Y\times_k\mu_2$ sends $1\otimes a-a\otimes1$ to
$D(a)\otimes\epsilon$. In $\Omega^1_{Y/X}$ we can write
$d_{Y/X}a=D(a)\epsilon$. This yields the claimed identification: 
\[
    \lambda(\nu^*d_{Y/X}a)=\lambda(\nu^*(D(a)\epsilon))=D(a)s_1=d_1(a)=d_{\nu}(\nu^*d_{Y/X}a).
\]
Therefore, the commutativity of the diagram \eqref{eq:map e} implies that for any $L\in U(k)$, the class $e(L)=[F^*_{X_1/k}V_L]$ belongs to the kernel $H=\langle s_1\rangle^{\perp}$ of the induced map on the first cohomology groups $H^1(\cdot s_1)\colon H^1(X_1,\mathcal{O}_{X_1})\to H^1(X_1,\Omega^1_{X_1/k})=k$. 
This completes the proof. 
\end{proof}

\begin{proof}[Proof of Proposition \ref{prop:nonordinary}]
For the proof, it suffices to show that there exists an $L\in U(k)$ such that the rank-two bundle $V_L$ (see \eqref{eq:V_L}) is stable and satisfies $F_{X_2/k}^*F_{X_1/k}^*V_L\simeq\mathcal O_{X_2}^{\oplus 2}$. Indeed, choose $R\in\Pic^0(X)$ with $R^{\otimes2}\simeq (\det\pi_*\mathcal O_Y)^{-1}$,
using the divisibility of the group $\Pic^0(X)$.
Then $R^{\otimes4}\simeq\shO_X$, so $E:=V_L\otimes R$ is
stable with trivial determinant and satisfies $F_X^{2*}E\simeq\shO_X^{\oplus2}$ as desired.

We first notice that $V_L$ is stable for almost all $L\in U(k)$. 
For $L\in U(k)$,
if $V_L$ is not stable, it has a line subbundle $A$ of
nonnegative degree. Adjunction gives a nonzero map $\pi^*A\to L$.
On the integral curve $Y$ it is injective with torsion cokernel;
since $\deg L=0$ and $\deg\pi^*A=2\deg A$, it follows that
$\deg A=0$, and we have $L\simeq\pi^*A$ and $F_{X_1/k}^*A\simeq\nu^*L\simeq\shO_{X_1}$. 
There are only finitely many such $A$, because $T$ is finite.
Hence only finitely many $L\in U(k)$ can give a nonstable
$V_L$.

Therefore, for the proof of the proposition, it suffices to show that there exists a positive dimensional subspace $W\subset U(k)$ such that for any $L\in W(k)$, the associated bundle $V_L$ satisfies $F_{X_2/k}^*F_{X_1/k}^*V_L\simeq\mathcal O_{X_2}^{\oplus 2}$. 
Consider the $k$-linear map $F_{X_2/k}^*:H^1(X_1,\mathcal O_{X_1})\to H^1(X_2,\mathcal O_{X_2})$.
The assumption \eqref{eq:a-number=1} gives $\operatorname{dim}\Ker(F_{X_2/k}^*)=1$.
Cartier--Serre duality identifies its adjoint with relative Cartier
from $H^0(X_2,\Omega^1_{X_2/k})$ to $H^0(X_1,\Omega^1_{X_1/k})$ \cite[\S2.4]{AchterHowe2019}.
As $\mathscr C_0\ne0$, our choice of $s_0$ puts $s_1$ in
the image of this adjoint, whence $\Ker(F_{X_2/k}^*)\subset H$ and $\dim F_{X_2/k}^*(H)=\dim H-\dim\Ker(F_{X_2/k}^*)=g-2$, where the last equality is due to \eqref{eq:a-number=1}. 
Let $W$ be the zero fiber of the $k$-morphism 
\[
U\xrightarrow{~e~}\mathbb{V}(H)\xrightarrow{~F_{X_2/k}^*~} \mathbb{V}(F^*_{X_2/k}(H)),
\]
where $e$ is the map from Lemma \ref{lem:map e}. 
Then, $F_{X_2/k}^*F_{X_1/k}^*V_L\simeq\mathcal O_{X_2}^{\oplus 2}$ for any $L\in W(k)$. Moreover, we have $\dim W\geq\dim U-\dim \mathbb{V}(F^*_{X_2/k}(H))=1$; see  \cite[\href{https://stacks.math.columbia.edu/tag/0B2L}{0B2L}(3)]{stacks-project}. This completes the proof. 
\end{proof}

\subsection{Closedness on the moduli space}\label{subsec:char2-closedness}

In this subsection, we give the proof of Theorem \ref{thm-int:char2-closedness}. Proposition \ref{prop:nonordinary} reduces the problem to the ordinary open $|\mathcal M_{g}^{\rm ord}|$. To establish the closedness of the loci $Z_{2,t}$ on $|\mathcal M_g^{\rm ord}|$, we need:

\begin{lem}\label{lem:char2-closedness}
Let $t\ge 2$. An ordinary curve $X$ belongs to $Z_{2,t}$ if and only if some
$N\in\Pic^0(X)[2^{t-1}]$ satisfies
\[
\begin{cases}
h^0(B_X\otimes N)\geq1,&N^{\otimes2}\not\simeq\shO_X,\\
h^0(B_X\otimes N)\geq2,&N^{\otimes2}\simeq\shO_X.
\end{cases}
\]
\end{lem}

\begin{proof}
Sufficiency follows from Proposition \ref{prop:split}, since its stable bundle
$G$ has $F^{t*}G\simeq
N^{\otimes2^{t-1}}\oplus N^{\otimes(-2^{t-1})}\simeq\shO_X^{\oplus2}$.
Conversely, let $E$ be a stable bundle counted by $s_X^{2,t}$.
Every $F^{i*}E$ is semistable, since a positive-degree line would
pull back to one in $F^{t*}E\simeq\shO_X^{\oplus2}$.
Choose the largest $r<t$ for which $G:=F^{r*}E$ is stable and
put $m:=t-r-1$. Then
$0\to N^{-1}\to F^*G\to N\to0$ is an extension of degree-zero
line bundles. After $m$ further pullbacks, $N^{\otimes2^m}$
is a degree-zero subbundle of $\shO_X^{\oplus2}$, hence trivial, and $N\in\Pic^0(X)[2^{t-1}]$.

If $N^{\otimes2}\not\simeq\shO_X$, adjunction gives a nonzero
map $G\to F_*N$. A rank-one image would be a positive-degree
line quotient $I$ of $G$, whereas its adjoint
$F^*I\to N$ forces $\deg I\leq0$. The map thus has
generic rank two, and its determinant is a nonzero section of
$\det(F_*N)$.  
By \cite[Lemma 2.8]{Joshi}, we have $\det(F_*N)\simeq B_X\otimes N$. This yields $h^0(B_X\otimes N)\geq1$.

If $N^{\otimes2}\simeq\shO_X$, tensoring the extension by
$N$ gives a self-extension of $\shO_X$. Its class in
$H^1(X,\shO_X)$ is killed by $F^{m*}$: the pulled-back
extension has trivial middle term and therefore splits.
Ordinarity makes Frobenius injective on $H^1(X,\mathcal O_X)$. 
The original extension $0\to N\to F^*G\to N\to0$ thus splits, and Proposition \ref{prop:split}
gives $h^0(B_X\otimes N)\geq2$. This completes the proof. 
\end{proof}

\begin{proof}[Proof of Theorem \ref{thm-int:char2-closedness}]
Proposition \ref{prop:split} with $N=\shO_X$ gives the formula for
$Z_{2,1}$, which is closed by upper semicontinuity of $h^0(B_X)$.
Proposition \ref{prop:nonordinary} puts every nonordinary curve in $Z_{2,2}$. Hence, $|\mathcal M_g|\setminus Z_{2,t}=|\mathcal M^{\rm ord}_g|\setminus Z_{2,t}$. 
We now fix $t\geq2$. 
It suffices to show the closedness of $Z_{2,t}$ on the ordinary open $|\mathcal M_g^{\rm ord}|$. 
Note that the existence and
uniqueness of the reduced closed substack follow from
\cite[\href{https://stacks.math.columbia.edu/tag/0509}{0509}]{stacks-project}.

Choose a smooth atlas $a:S\to\mathcal M_g^{\mathrm{ord}}$ with curve $\mathcal X\to S$. After a further smooth cover, still denoted by $S$, the curve has a section; one can use
$\mathcal X\to S$ itself, with the diagonal after base change.
Put $C:=\mathcal X^{(1)}$,
$\mathcal B:=\operatorname{coker}(\shO_C\to
F_{\mathcal X/S*}\shO_{\mathcal X})$, and $J:=\Pic^0_{C/S}$.
The induced section of $C\to S$ gives a normalized Poincar\'e
line bundle on $C\times_S J$
\cite[\href{https://stacks.math.columbia.edu/tag/0B9N}{0B9N}]{stacks-project}.

Set $n:=t-1$ and $T:=J[2^n]$. The factorization
$[2^n]=V_J^n\circ F_J^n$ gives a surjection
$T\to Q:=\Ker(V_J^n)$ with kernel $\Ker(F_J^n)$.
Here $J^{(n)}=J\times_{S,F_S^n}S$, and
$F_J^n:J\to J^{(n)}$ and $V_J^n:J^{(n)}\to J$
are the iterated relative Frobenius and Verschiebung.
Since the family is ordinary, $Q$ is finite
\'etale and $T\to Q$ is bijective on geometric points.
Thus the open-and-closed subschemes
$T_0:=T\times_Q Q[2]$ and $T_1:=T\setminus T_0$ distinguish
$N^{\otimes2}\simeq\shO$ and $N^{\otimes2}\not\simeq\shO$
on geometric fibers. Both $q_i:T_i\to S$ are finite.

Restrict the Poincar\'e bundle to $C\times_S T_i$.
Upper semicontinuity makes the condition
$h^0(\mathcal B_s\otimes N)\geq2$ on $T_0$, respectively
$h^0(\mathcal B_s\otimes N)\geq1$ on $T_1$, a closed subset $W_i$. 
Hence $D:=|q_0|(W_0)\cup|q_1|(W_1)$ is closed in
$|S|$. Set $W:=Z_{2,t}\cap|\mathcal M_g^{\mathrm{ord}}|$.
For a geometric point $s:\operatorname{Spec}\Omega\to S$,
 $s\in D$ precisely when some
$N\in J_s[2^{t-1}](\Omega)$ satisfies the corresponding
condition of Lemma \ref{lem:char2-closedness}. After the scalar twist relating
relative and absolute Frobenius, Lemma \ref{lem:char2-closedness} says precisely
that $[\mathcal X_s]\in W$. Thus
$D=|a|^{-1}(W)$. Since $|a|$ is open and surjective,
$|\mathcal M_g^{\mathrm{ord}}|\setminus W
=|a|(|S|\setminus D)$ is open
\cite[\href{https://stacks.math.columbia.edu/tag/04XL}{04XL}]{stacks-project}. 
This completes the proof. 
\end{proof}

\subsection{Generic exclusion}\label{subsec:generic curve}

The goal of this subsection is to prove Theorem \ref{thm-int:generic curve}.

\begin{defn}\label{def:theta_B}
We denote by $\Theta_X:=\Theta_{B_X}$ the {\it Raynaud's theta divisor} associated with the bundle $B_X$ in the sense of \cite[\S4]{Ray82}. By definition, this is an effective Cartier divisor on the Jacobian $J_X:=\Pic^0_{X/k}$ satisfying 
\[
L\in \Theta_X(k)\quad\text{if and only if}\quad h^0(B_X\otimes L)>0
\]
for any $L\in J_X(k)=\Pic^0(X)$. We say that the curve $X$ has {\it no vanishing theta-null} if $X$ is ordinary and if all nonzero $2$-torsion points are smooth points of $\Theta_X$; see \cite[Def.\ 2.12]{LP02}.
\end{defn}

\begin{lem}\label{lem:theta-null}
\begin{enumerate}
\item Any ordinary genus $2$ curve has no vanishing theta-null.

\item The geometric generic curve of genus $g\ge 2$ has no vanishing theta-null. 

\item If $X$ has no vanishing theta-null, then $[X]\not\in Z_{2,2}$.

\item Let $t\ge 3$ be an integer. If $X$ has no vanishing theta-null, then  
\[
[X]\in Z_{2,t}\quad\text{if and only if}\quad\Theta_X(k)\cap (J_X[2^{t-1}](k)\setminus J_X[2](k))\neq\varnothing.
\]
\end{enumerate}
\end{lem}

\begin{proof}
For (1), let $X$ be an ordinary genus $2$ curve over $k$. Recall from the proof of \cite[Prop.\ 4.1]{Pauly} that any nonzero $2$-torsion points $N$ are contained in $\Theta_X$, but there is no stable rank $2$ bundle $G$ such that $F^*G\simeq N\oplus N$ for any $N\in J_X[2](k)$. Hence, by Proposition \ref{prop:split}, we have $h^0(B_X\otimes N)=1$. This together with \cite[Lem.\ 2.10(1)]{LP02} implies that $X$ has no vanishing theta-null. The second one (2) is due to \cite[Prop.\ 3.1(1)]{LP02}. According to \cite[Lem.\ 2.10(1)]{LP02} again, if $X$ has no vanishing theta-null, for any $N\in J_X[2](k),\neq 0$, we have $h^0(B_X\otimes N)=1$. Hence, by Lemma \ref{lem:char2-closedness}, the claim (3) holds true.  
The last assertion (4) is a consequence of this together with the same lemma for $t\ge 3$. 
\end{proof}

\begin{lem}(cf.~\cite[Lemma 2.6 and \S2.5]{LP02})\label{lem:cap theta_B+Q}
If $X$ is an ordinary genus $g\ge 2$ curve, then 
\[
\bigcap_{Q\in J_X[2](k)}(\Theta_{X}(k)+Q)=\varnothing. 
\]
\end{lem}

\begin{proof}
As $\Theta_X$ is a translation of the classical theta divisor for the Jacobian $J_X$; see \cite[Prop.\ 1.8.1]{Ray82}, it defines a principal polarization for the $g$-dimensional abelian variety $J_X$, hence $h^0(J_X,\shO_{J_X}(2\Theta_X))=2^g$, and the linear system $|2\Theta_X|$ has no base points (cf.~\cite[II.6]{Mumford08}). 
According to \cite[Lem.\ 2.6 and \S2.5]{LP02}, if we denote by $\theta_Q\in H^0(J_X,\shO_{J_X}(\Theta_X+Q))$ the canonical section for any $Q\in J_X[2](k)\simeq (\Z/2\Z)^g$, then $\{\theta_Q^2\}_{Q\in J_X[2](k)}$ form a basis of the linear space $H^0(J_X,\shO_{J_X}(2\Theta_X))$. Therefore, the base-point freeness of $|2\Theta_X|$ implies that 
$\bigcap_{Q\in J_X[2](k)}(\Theta_X(k)+Q)=\bigcap_{Q\in J_X[2](k)}\{\theta^2_Q=0\}=\varnothing$. 
\end{proof}

\begin{proof}[Proof of Theorem \ref{thm-int:generic curve}]
Let $X$ be the geometric generic curve of genus $g\ge 2$. 
By Lemma~\ref{lem:theta-null}(2), $X$ has no vanishing
theta-null. Hence $[X]\notin Z_{2,2}$ by Lemma~\ref{lem:theta-null}(3), and
$Z_{2,1}\subseteq Z_{2,2}$ gives the assertion for $t=1$ as well.
For $t\geq 3$, Lemma~\ref{lem:theta-null}(4) reduces the assertion to showing that
$\Theta_X$ contains no geometric point of exact order $2^m$ for
$2\leq m\leq t-1$.

Let $\sS\coloneqq\sM_g^{\ord}$, and let $S\to\sS$ be the scheme parametrizing ordinary curves equipped
with a basis of tricanonical differentials (cf.~\cite[paragraph above Lem.~5.2]{AP08}). This is a
$\mathrm{GL}_{5g-5}$-torsor over the smooth integral stack $\sS$,
so $S$ is smooth and integral. Set $K\coloneqq k(S)$ and
$\Omega\coloneqq\overline K$, and let $C/K$ be the generic fiber
of the universal curve over $S$. We may take $X=C_\Omega$, since
extension of algebraically closed fields preserves both the geometric
points of each finite torsion subgroup and the dimensions
$h^0(B_X\otimes L)$. Writing $\bar\eta$ for the resulting
geometric points of $S$ and $\sS$, we have surjections
\[
\operatorname{Gal}(\Omega/K)\twoheadrightarrow
\pi_1(S,\bar\eta)\twoheadrightarrow\pi_1(\sS,\bar\eta).
\]
The first follows from the normality of $S$
\cite[\href{https://stacks.math.columbia.edu/tag/0BQM}{0BQM}]{stacks-project},
and the second is proved in \cite[proof of Lem.~5.2]{AP08}.

Fix $m\geq 2$. Every
element of $\pi_1(\sS,\bar\eta)$ acts on $J_X[2^m](\Omega)$
as some $\sigma\in\operatorname{Gal}(\Omega/K)$. Let $u_\sigma$
be the semilinear automorphism of $X=C_\Omega$ induced by $\sigma$,
and write ${}^{\sigma}\!L\coloneqq u_\sigma^*L$. By functoriality
of the absolute Frobenius
\cite[\href{https://stacks.math.columbia.edu/tag/0CC7}{0CC7}]{stacks-project},
$u_\sigma$ commutes with $F_X$. Pulling back the exact sequence \eqref{eq:B_X} therefore
gives a canonical isomorphism $u_\sigma^*B_X\simeq B_X$.
Pullback of sections now gives a semilinear bijection
\[
H^0(X,B_X\otimes L)\xrightarrow{\ \sim\ }
H^0(X,B_X\otimes{}^\sigma\!L), 
\]
hence $L\in\Theta_X(\Omega)$ if and only if
${}^{\sigma}\!L\in\Theta_X(\Omega)$; see Definition \ref{def:theta_B}. 
Consequently, $\Theta_X(\Omega)\cap J_X[2^m](\Omega)$ is stable under the full
monodromy action.

By \cite[Prop.~4.8]{AP08}, applied with $p=2$ and $p$-rank $g$,
the monodromy on the maximal \'etale quotient of the $2$-divisible
group of the universal Jacobian has image $\mathrm{GL}_g(\Z_2)$.
Its reduction modulo $2^m$ is $\mathrm{GL}_g(\Z/2^m\Z)$,
which acts transitively on points of exact order $2^m$, since these
are precisely the vectors that extend to a basis of
$(\Z/2^m\Z)^g$.

Suppose that $N\in\Theta_X(\Omega)$ has exact order $2^m$ for
some $m\geq 2$. By stability and transitivity, every point of the same order lies on $\Theta_X(\Omega)$. For each $Q\in J_X[2](\Omega)$, the
point $N+Q$ still has exact order $2^m$, since
$2^{m-1}(N+Q)=2^{m-1}N\neq 0$. Thus $N+Q\in\Theta_X(\Omega)$
for every $Q$. As $Q=-Q$, it follows that $N\in\bigcap_{Q\in J_X[2](\Omega)}\bigl(\Theta_X(\Omega)+Q\bigr)$, 
contrary to Lemma~\ref{lem:cap theta_B+Q}. This proves that $[X]\notin Z_{2,t}$ for
every $t\geq 1$.
\end{proof}

\section{Unboundedness of the closed loci for genus $2$ curves}\label{subsec:unbounded}

In this section, we prove Theorems \ref{thm-int:Sigma} and \ref{thm-int:local pi}. 
Let $k:=k_0:=\overline{\mathbb F}_2$. 
Fix a primitive cube root of unity $\zeta\in k_0$. In the connected
modular curve $Y(3)$ with Weil pairing $\zeta$ \cite[Cor.~10.9.2]{KM85}, let $S$ be the open
locus $j\notin\mathbb F_{16}$. 
It is ordinary, since $j=0$ is the only supersingular value. For the universal curve $E/S$,
let $E':=E^{(3)}:=E\times_{S,F_S^3}S$ be its twist by the third power of absolute Frobenius on $S$,
and let $\Phi:=F_{E/S}^{(3)}\colon E\to E'$ be the third iterated relative Frobenius.
Its degree is $\operatorname{deg}{\Phi}=8$, so $\varphi\coloneqq \Phi |_{E[3]}$ is an anti-isometry
by the identity 
\begin{equation}\label{eq:anti isometry}
e_3^{E'}(\Phi(P),\Phi(Q))=e_3^E(P,Q)^8=e_3^E(P,Q)^{-1}.
\end{equation}
Its graph $\Gamma_{\varphi}\subset (E\times_SE')[3]$ is the kernel of the isogeny $h(P,Q)=([3]P,Q-\Phi(P))$ from
$A\coloneqq E\times_S E'$ onto itself. Using the product polarization $\lambda_{\mathrm{prod}}\colon A\xrightarrow{\sim}A^\vee$
to identify $A$ with its dual $A^{\vee}$, put
\[
    \lambda\coloneqq\begin{pmatrix}\relax [3]&\widehat \Phi\\ \Phi&[3]\end{pmatrix}\colon E\times_SE'\arr E\times_SE'.
\]
Since $\widehat \Phi\circ \Phi=[8]$ and $\Phi\circ\widehat \Phi=[8]$, we have 
\[\lambda^{-1}=\begin{pmatrix}\relax [3]&-\widehat \Phi\\ -\Phi&[3]\end{pmatrix}\text{, and }h^\vee\lambda h=
\begin{pmatrix}
[3]&-\widehat \Phi\\
0&1
\end{pmatrix}\begin{pmatrix}\relax [3]&\widehat \Phi\\ \Phi&[3]\end{pmatrix}\begin{pmatrix}
[3]&0\\
-\Phi&1
\end{pmatrix}=3\lambda_{\rm prod}.
\]
The graph $\Gamma_{\varphi}$ is an isotropic subgroup of $A[3]$. Indeed, since the Weil pairing of the product polarization $e_{3,\mathrm{prod}}$ is the product of paring of the individual factor, we have 
\[
e_{3,\mathrm{prod}}\bigl((P,\Phi(P)),(Q,\Phi(Q))\bigr)
=e_3^E(P,Q)\,e_3^{E'}(\Phi(P),\Phi(Q))
\overset{\eqref{eq:anti isometry}}{=}1.
\]
But the graph $\Gamma_{\varphi}$ has rank $9$, while $A[3]$ has rank $9^2=81$. Therefore, $\Gamma_{\varphi}$ is the maximal isotropic subgroup of $A[3]$.
Thanks to \cite[Prop.~1.1]{Kani97},  $\lambda$ is the principal polarization of the quotient by
the subgroup $\Gamma_{\varphi}$.

By Kani's reducibility criterion \cite[Thm.~3]{Kani97}, a decomposable
geometric fiber $(A_s,\lambda_s)$ would give an isogeny $u\colon E_s\to E'_s$ of degree $2$.
Since $u$ is of degree 2, either it or its dual is purely inseparable. Any purely inseparable map of degree $2$ between smooth projective curves over $k_0$ the relative
Frobenius up to an isomorphism of the target. Writing $j=j(E_s)$ and $j(E'_s)=j(E_s^{(3)})=j^8$,
we obtain $j^8=j^2$, hence $j^4=j$, if $u$ is purely inseparable (so $E_s'=E_s^{(3)}\simeq E_s^{(1)}$); or $j=j^{16}$ if $u^\vee$ is purely inseparable (so $E_s\simeq {E'}_s^{(1)}=E_s^{(4)}$). Both imply $j\in\mathbb F_{16}$.
The genus-two Torelli open immersion
$\mathcal M_2\simeq\mathcal A_2\setminus\mathcal A_{1,1}$ (cf.~\cite[\S 5]{vdG15}) therefore
gives a smooth genus-two curve $C/S$ with polarized Jacobian
$(A,\lambda)$. Its fibers are ordinary since $A=E\times_S E'$.
Write 
\[
f\colon S\longrightarrow\mathcal M_{2,k_0}^{\mathrm{ord}}
\]
for the corresponding moduli map.

\begin{lem}\label{lem:Sigma}
Let $\overline{\eta}$ denote the geometric generic point of the curve $S$. We have $f(\overline{\eta})\not\in Z_{2,t}$ for every $t\ge 1$. 
\end{lem}

\begin{proof}
Write $\Omega:=\overline{k_0(S)}$, $J:=J_{C_\Omega}=A_{\Omega}=E_{\Omega}\times E'_{\Omega}$, and
$\Theta:=\Theta_{{C_\Omega}}$ (cf.~Definition \ref{def:theta_B}). Recall from Lemma \ref{lem:theta-null} that  the ordinary genus-two
curve $C_{\Omega}$ belongs to $Z_{2,t}$ for some $t\ge 1$ precisely when the theta divisor $\Theta$ 
contains a point of order $2^m$ for some $m\geq2$, and  that all three nonzero points of $J[2](\Omega)$ lie on $\Theta$. 
For $0\ne T\in J[2](\Omega)$, we have
\begin{equation}\label{eq:translation intersection}
(\Theta\cap(\Theta+T))(\Omega)=J[2](\Omega)\setminus\{0,T\}.
\end{equation}
Indeed, since $\Theta$ is a translate of the classical theta divisor $\Theta_{\rm cl}=C_\Omega$; see \cite[Prop.\ 1.8.1]{Ray82},  
we have $\Theta+T\neq\Theta$, and  
\[\Theta\cdot (\Theta+T)=C_{\Omega}^2=\deg\omega_{C_{\Omega}}=2g(C_{\Omega})-2=2.\]
Now write $J[2](\Omega)=\{0,T,P,Q\}$, with $Q=P+T$. 
Translation by $T$ interchanges $P,Q$, so both lie on $\Theta+T$. This implies that the degree 2 intersection divisor
$\Theta\cap(\Theta+T)$ equals $[P]+[Q]$. This proves \eqref{eq:translation intersection}.

By Igusa's theorem \cite[Cor.~12.6.2(1),(2)]{KM85}, the Igusa curve over $S$: 
\[I_m\coloneqq\mathrm{Isom}_{\mathrm{grp.sch.}}((\Z/2^m\Z)_S,E[2^m]_\et)\to S\] is
a \emph{connected} $(\mathbb Z/2^m\mathbb Z)^\times_S$-torsor. Its geometric generic fiber $I_m(\Omega)$ is identified with the set of generators of the group $E[2^m](\Omega)$. 
Since the generic fiber of the Igusa curve is irreducible, the Galois group $\Gal(\Omega/k_0(S))$ acts transitively on 
$I_m(\Omega)$. That is, for any generator $P$ of the group $E[2^m](\Omega)$ and any scalar $u\in(\Z/2^m\Z)^{\times}$, there is a $\sigma\in\Gal(\Omega/k_0(S))$ such that $\sigma(P)=uP$. Moreover, as $P$ is a generator of  $E[2^m](\Omega)$ and the Galois action is via group homomorphisms, $\sigma(P')=uP'$ for all $P'\in E[2^m](\Omega)$.
The isomorphism $E[2^m](\Omega)\xrightarrow{\sim}E'[2^m](\Omega)$ induced by $\Phi=F^{(3)}_{E/S}$ (see the first paragraph of this \S) is Galois equivariant. Thus the same $\sigma$ acts as multiplication by $u$ on $J[2^m](\Omega)=E[2^m](\Omega)\times E'[2^m](\Omega)$.

Suppose that $N\in\Theta(\Omega)$
has order $2^m$ with $m\geq2$, and put $T=2^{m-1}N$. Then $T$ is a nonzero point of order 2. Taking $u=1+2^{m-1}$, we obtain $\sigma\in\Gal(\Omega/k_0(S))$ such that $\sigma(N)=uN=T+N$. 
Hence, similarly as in the proof of Theorem \ref{thm-int:generic curve}, the equality \eqref{eq:translation intersection} forces $N\in J[2](\Omega)$, which is a  contradiction. This completes the proof.  
\end{proof}

\begin{proof}[Proof of Theorem \ref{thm-int:Sigma}]
Put $\Sigma_t\coloneqq Z_{2,t}\cap|\mathcal M_{2,k_0}^{\mathrm{ord}}|$, and
write $\Sigma\coloneqq\bigcup_{t\geq1}\Sigma_t$. For the proof of the theorem, it suffices to show that $\Sigma$
is not closed. Since the $\Sigma_t$ form an increasing sequence of
closed subsets, it follows that $\Sigma_t\subsetneq\Sigma_{t+1}$ for
infinitely many $t$. 
We will show that $f^{-1}(\Sigma)$ is not closed in the curve $S$. By Lemma \ref{lem:Sigma}, we have $f^{-1}(\Sigma)\neq S$. Therefore, it suffices to show that $f^{-1}(\Sigma)$ contains infinitely many points. 

For each $n\geq3$, put $q=2^n$. By
\cite[Thms.~4.1 and~4.2(2)]{Waterhouse}, choose an ordinary elliptic curve
$E_q/\mathbb F_q$ whose $q$-Frobenius $\pi_q$ has trace 1 and whose
endomorphism ring is $\mathbb Z[\pi_q]$. Thus the characteristic polynomial of
$\pi_q$ is $P(T)=T^q-T+q$. For an ordinary elliptic curve $E$, $\End(E)$ is
commutative (cf.~\cite[Thm.~7.2]{Waterhouse}). This implies that
$u\pi_q=\pi_qu=u^\sigma\pi_q$, for all $u\in\End(E)$ and $\sigma\colon x\mapsto
x^q$.
Since $\pi_q$ is faithfully flat, we have $u=u^\sigma$, hence $u$ is defined over
$\mathbb F_q$. If we have the same geometric $j$-invariant $j(E_q)=j(E_{q'})$,
then
\[\Z[\pi_q]=\End(E_q\otimes_{\F_q}k_0)\cong\End(E_{q'}\otimes_{\F_{q'}}k_0)=\Z[\pi_{q'}].\]
Counting the discriminants gives $1-4q=1-4q'$. Hence $q=q'$. Discard the finitely many in
$\mathbb F_{16}$ and choose any $E_q$ above each remaining
$j(E_q)$. For each $E_q$ we choose a basis $(P,Q)$ on $E_q[3](k_0)$ with the
Weil paring $e_3(P,Q)=\zeta$. Put $s_q\coloneqq(E_q\otimes_{\mathbb
F_q}k_0,P,Q)\in S(k_0)$. Since $E_q$ is defined over $\F_q$ and so is the
relative Frobenius map $F^{(3)}_{E_q/\F_q}\colon E_q\to E_q'$, the polarized fiber
$(A_{s_q},\lambda_{s_q})$ has an $\F_q$-model $(A_q,\lambda_q)$. Genus-two
Torelli (cf.~\cite[Thm.~1.3]{HNR09})
gives the corresponding curve $C_q/\mathbb F_q$ whose Jacobian $J_{C_q}$ with
its canonical polarization is isomorphic to
$(A_q,\lambda_q)$. Then $J_{C_q}$ is
$\mathbb F_q$-isogenous to $E_q^2$. In particular, the characteristic polynomial of the Frobenius of $J_{C_q}$
equals $P(T)^2$.

Consequently $\#J_{C_q}(\mathbb F_q)=P(1)^2=q^2$ by \cite[Thm~(16.7)(i)]{EGM} and
$\#C_q(\mathbb F_q)=q+1-2=q-1$ by the Lefschtz trace formula \cite[\href{https://stacks.math.columbia.edu/tag/03V8}{03V8}]{stacks-project}. The map
$x\mapsto\mathcal O_{C_q}(x)\otimes B_{C_q}^{-1}$
identifies $C_q$ over $\mathbb F_q$ with $\Theta_{B_{C_q}}$.
The latter therefore contains $q-1>4$ rational points in the
$2$-group $J_{C_q}(\mathbb F_q)$, whereas $J_{C_q}[2](k_0)$
has only four points. Lemma \ref{lem:theta-null}(4) gives $s_q\in f^{-1}(\Sigma)$.
Thus $f^{-1}(\Sigma)$ contains infinitely many closed points of the integral curve $S$. This completes the proof. 
\end{proof}

We now turn to the proof of Theorem \ref{thm-int:local pi}.

\begin{lem}\label{lem:Invariant of the fundamental group} Let $X_1,X_2$ be two smooth projective curves over an algebraically
    closed field $k$ with $\pi^{\rm loc}(X_1)\simeq \pi^{\rm loc}(X_2)$. Then
    $s_{X_1}^{r,t}=s_{X_2}^{r,t}$ for all $r\geq 2$ and $t\geq 1$.
\end{lem}

\begin{proof} Let $\Pi_{X/k}^{\NN,\L}$ denote the Nori local fundamental
    gerbe of a smooth projective connected curve $X$ over $k$ (cf.~\cite[Def.~4.1,
    Thm.~7.1]{TZ1}). Then we have
    \begin{equation}\label{eq:the same fundamental gerbe}\Pi_{X_1/k}^{\NN,\L}\simeq B\pi^{\rm loc}(X_1)\simeq B\pi^{\rm
    loc}(X_2)\simeq\Pi_{X_2/k}^{\NN,\L}
    \end{equation}
    see \cite[\S2]{RTZ2017}. Put $\operatorname{S}_t(X)\coloneqq
    \set{V\in\Vect(X)|{F_X^{t^*}}V\cong \sO_X^{\oplus \operatorname{rank} V}}$ and
    $S_\infty(X)\coloneqq\varinjlim_{t\in\N}S_t$. The universal map $\pi\colon
    X\to \Pi_{X/k}^{\NN,\L}$ induces an equivalence 
    $\Vect(\Pi_{X/k}^{\NN,\L})\simeq \operatorname{S}_\infty(X)$. Thus $V\in
    \operatorname{S}_t(X)$ if and only if the $t$-th Frobenius pullback of the
    corresponding bundle $E$ in $\Vect(\Pi_{X/k}^{\NN,\L})$ is trivial. 
    Since
    wedge products commute with pullbacks, $\operatorname{det}V$ is trivial
    exactly when $\operatorname{det}E$
    is trivial. A bundle $V\in S_\infty(X)$ is stable if and only if it is simple
    in $S_\infty(X)$. Indeed, every object of $S_\infty(X)$ is semistable of
    degree 0. Conversely, if $V\in S_t(X)$ and $W\subset V$ is a degree 0
    subbundle, then $(F_X^tW)^\vee$ is a globally generated bundle of degree 0.
    Choose a closed point $x\in X$. If $E$ is of rank $n$, then we can choose
    global sections $s_1,\dots,s_n$ whose value in $E_x\otimes\kappa(x)$ form
    a basis. Then the induced map $\phi\colon\sO_X^{\oplus n}\to E$ has a
    nonzero determinant $\det\phi$. Since $\det E$ is of degree 0,
    $\det\phi$ is an isomorphism, so $\phi$ is an isomorphism. Equation \eqref{eq:the same fundamental gerbe} then implies
    that $s_{X_1}^{r,t}=s_{X_2}^{r,t}$ for all $r\geq 2$ and $t\geq 1$.
\end{proof}

\begin{proof}[Proof of Theorem \ref{thm-int:local pi}] 
For an ordinary genus-two curve $X$, let $\ell_2(X)$
denote the least positive integer $t$ for which $X$ admits a stable
rank-two vector bundle with trivial determinant killed by the $t$-fold
Frobenius pullback, with $\ell_2(X)=\infty$ if no such bundle exists.
By Lemma \ref{lem:Invariant of the fundamental group},
$\ell_2(X)$ is determined by the isomorphism class of the local
fundamental group scheme of $X$. Theorem \ref{thm-int:Sigma} implies that $\ell_2(X)$
takes infinitely many distinct finite values on ordinary genus-two
curves. Therefore their local fundamental group schemes have infinitely
many distinct isomorphism classes.
\end{proof}


\sloppy

\printbibliography

@article {AP08,
    AUTHOR = {Achter, Jeffrey D. and Pries, Rachel},
     TITLE = {Monodromy of the {$p$}-rank strata of the moduli space of
              curves},
   JOURNAL = {Int. Math. Res. Not. IMRN},
  FJOURNAL = {International Mathematics Research Notices. IMRN},
      YEAR = {2008},
    NUMBER = {15},
     PAGES = {Art. ID rnn053, 25},
      ISSN = {1073-7928,1687-0247},
   MRCLASS = {14H10 (11G20 14D05)},
  MRNUMBER = {2438069},
MRREVIEWER = {Pierre\ A.\ Lochak},
       DOI = {10.1093/imrn/rnn053},
       URL = {https://doi.org/10.1093/imrn/rnn053},
}

@book {BLR90,
    AUTHOR = {Bosch, Siegfried and L\"{u}tkebohmert, Werner and Raynaud, Michel},
     TITLE = {N\'{e}ron models},
    SERIES = {Ergebnisse der Mathematik und ihrer Grenzgebiete (3) [Results
              in Mathematics and Related Areas (3)]},
    VOLUME = {21},
 PUBLISHER = {Springer-Verlag, Berlin},
      YEAR = {1990},
     PAGES = {x+325},
      ISBN = {3-540-50587-3},
   MRCLASS = {14K15 (11G10 14L15)},
  MRNUMBER = {1045822},
MRREVIEWER = {James Milne},
       DOI = {10.1007/978-3-642-51438-8},
       URL = {https://doi.org/10.1007/978-3-642-51438-8},
}

@article{HNR09,
  author = {Howe, Everett W. and Nart, Enric and Ritzenthaler, Christophe},
  title = {Jacobians in isogeny classes of abelian surfaces over finite fields},
  journal = {Annales de l'Institut Fourier},
  volume = {59},
  number = {1},
  year = {2009},
  pages = {239--289},
  doi = {10.5802/aif.2430},
  url = {https://aif.centre-mersenne.org/articles/10.5802/aif.2430/}
}

@book {Huybrechts-Lehn2010,
    AUTHOR = {Huybrechts, Daniel and Lehn, Manfred},
     TITLE = {The geometry of moduli spaces of sheaves},
    SERIES = {Cambridge Mathematical Library},
   EDITION = {Second},
 PUBLISHER = {Cambridge University Press, Cambridge},
      YEAR = {2010},
     PAGES = {xviii+325},
      ISBN = {978-0-521-13420-0},
   MRCLASS = {14D20 (14F05)},
  MRNUMBER = {2665168},
       DOI = {10.1017/CBO9780511711985},
       URL = {https://doi.org/10.1017/CBO9780511711985},
}

@article {Joshi,
    AUTHOR = {Joshi, Kirti and Ramanan, S. and Xia, Eugene Z. and Yu,
              Jiu-Kang},
     TITLE = {On vector bundles destabilized by {F}robenius pull-back},
   JOURNAL = {Compos. Math.},
  FJOURNAL = {Compositio Mathematica},
    VOLUME = {142},
      YEAR = {2006},
    NUMBER = {3},
     PAGES = {616--630},
      ISSN = {0010-437X,1570-5846},
   MRCLASS = {14H60 (13A35 14D20)},
  MRNUMBER = {2231194},
MRREVIEWER = {Georg\ Hein},
       DOI = {10.1112/S0010437X05001788},
       URL = {https://doi.org/10.1112/S0010437X05001788},
}

@article {Kani97,
    AUTHOR = {Kani, Ernst},
     TITLE = {The number of curves of genus two with elliptic differentials},
   JOURNAL = {J. Reine Angew. Math.},
  FJOURNAL = {Journal f\"{u}r die Reine und Angewandte Mathematik. [Crelle's
              Journal]},
    VOLUME = {485},
      YEAR = {1997},
     PAGES = {93--121},
      ISSN = {0075-4102,1435-5345},
   MRCLASS = {14H30},
  MRNUMBER = {1442190},
MRREVIEWER = {H.\ Lange},
       DOI = {10.1515/crll.1997.485.93},
       URL = {https://doi.org/10.1515/crll.1997.485.93},
}

@book {KM85,
    AUTHOR = {Katz, Nicholas M. and Mazur, Barry},
     TITLE = {Arithmetic moduli of elliptic curves},
    SERIES = {Annals of Mathematics Studies},
    VOLUME = {108},
 PUBLISHER = {Princeton University Press, Princeton, NJ},
      YEAR = {1985},
     PAGES = {xiv+514},
      ISBN = {0-691-08349-5; 0-691-08352-5},
   MRCLASS = {11G05 (11F11 14G25 14K15)},
  MRNUMBER = {772569},
MRREVIEWER = {Kenneth\ A.\ Ribet},
       DOI = {10.1515/9781400881710},
       URL = {https://doi.org/10.1515/9781400881710},
}

@article {LLR04,
    AUTHOR = {Liu, Qing and Lorenzini, Dino and Raynaud, Michel},
     TITLE = {N\'{e}ron models, {L}ie algebras, and reduction of curves of
              genus one},
      NOTE = {[See corrigendum in: 3858404]},
   JOURNAL = {Invent. Math.},
  FJOURNAL = {Inventiones Mathematicae},
    VOLUME = {157},
      YEAR = {2004},
    NUMBER = {3},
     PAGES = {455--518},
      ISSN = {0020-9910,1432-1297},
   MRCLASS = {14G20 (11G07 14H25 14H40)},
  MRNUMBER = {2092767},
MRREVIEWER = {Frank\ Herrlich},
       DOI = {10.1007/s00222-004-0342-y},
       URL = {https://doi.org/10.1007/s00222-004-0342-y},
}

@article {LP02,
    AUTHOR = {Laszlo, Y. and Pauly, C.},
     TITLE = {The action of the {F}robenius maps on rank {$2$} vector
              bundles in characteristic {$2$}},
   JOURNAL = {J. Algebraic Geom.},
  FJOURNAL = {Journal of Algebraic Geometry},
    VOLUME = {11},
      YEAR = {2002},
    NUMBER = {2},
     PAGES = {219--243},
      ISSN = {1056-3911,1534-7486},
   MRCLASS = {14H60},
  MRNUMBER = {1874113},
MRREVIEWER = {H.\ Lange},
       DOI = {10.1090/S1056-3911-01-00310-1},
       URL = {https://doi.org/10.1090/S1056-3911-01-00310-1},
}

@article {MS08,
    AUTHOR = {Mehta, V. B. and Subramanian, S.},
     TITLE = {Some remarks on the local fundamental group scheme},
   JOURNAL = {Proc. Indian Acad. Sci. Math. Sci.},
  FJOURNAL = {Indian Academy of Sciences. Proceedings. Mathematical
              Sciences},
    VOLUME = {118},
      YEAR = {2008},
    NUMBER = {2},
     PAGES = {207--211},
      ISSN = {0253-4142,0973-7685},
   MRCLASS = {14L15},
  MRNUMBER = {2423233},
MRREVIEWER = {Alan\ Koch},
       DOI = {10.1007/s12044-008-0013-9},
       URL = {https://doi.org/10.1007/s12044-008-0013-9},
}

@book {Mumford08,
    AUTHOR = {Mumford, David},
     TITLE = {Abelian varieties},
    SERIES = {Tata Institute of Fundamental Research Studies in Mathematics},
    VOLUME = {5},
      NOTE = {With appendices by C. P. Ramanujam and Yuri Manin,
              Corrected reprint of the second (1974) edition},
 PUBLISHER = {Tata Institute of Fundamental Research, Bombay; by Hindustan
              Book Agency, New Delhi},
      YEAR = {2008},
     PAGES = {xii+263},
      ISBN = {978-81-85931-86-9; 81-85931-86-0},
   MRCLASS = {14Kxx},
  MRNUMBER = {2514037},
}

@article {Nori82,
    AUTHOR = {Nori, Madhav V.},
     TITLE = {The fundamental group-scheme},
   JOURNAL = {Proc. Indian Acad. Sci. Math. Sci.},
  FJOURNAL = {Indian Academy of Sciences. Proceedings. Mathematical
              Sciences},
    VOLUME = {91},
      YEAR = {1982},
    NUMBER = {2},
     PAGES = {73--122},
      ISSN = {0253-4142},
   MRCLASS = {14E25 (14F05 14L15)},
  MRNUMBER = {682517},
       DOI = {10.1007/BF02967978},
       URL = {https://doi.org/10.1007/BF02967978},
}

@article {Pauly,
    AUTHOR = {Pauly, Christian},
     TITLE = {A smooth counterexample to {N}ori's conjecture on the
              fundamental group scheme},
   JOURNAL = {Proc. Amer. Math. Soc.},
    VOLUME = {135},
      YEAR = {2007},
    NUMBER = {9},
     PAGES = {2707--2711},
       DOI = {10.1090/S0002-9939-07-08805-3},
       URL = {https://math.univ-cotedazur.fr/u/pauly/sce.pdf},
}

@article {Ray82,
    AUTHOR = {Raynaud, Michel},
     TITLE = {Sections des fibr\'es vectoriels sur une courbe},
   JOURNAL = {Bull. Soc. Math. France},
  FJOURNAL = {Bulletin de la Soci\'et\'e{} Math\'ematique de France},
    VOLUME = {110},
      YEAR = {1982},
    NUMBER = {1},
     PAGES = {103--125},
      ISSN = {0037-9484},
   MRCLASS = {14F05 (14E20)},
  MRNUMBER = {662131},
MRREVIEWER = {P.\ E.\ Newstead},
       URL = {http://www.numdam.org/item?id=BSMF_1982__110__103_0},
}

@article {RTZ2017,
    AUTHOR = {Romagny, Matthieu and Tonini, Fabio and Zhang, Lei},
     TITLE = {The arithmetic local {N}ori fundamental group},
   JOURNAL = {Trans. Amer. Math. Soc.},
  FJOURNAL = {Transactions of the American Mathematical Society},
    VOLUME = {374},
      YEAR = {2021},
    NUMBER = {12},
     PAGES = {8869--8885},
      ISSN = {0002-9947},
   MRCLASS = {14G32 (14A20 14H30 14L15 14L30)},
  MRNUMBER = {4337931},
       DOI = {10.1090/tran/8504},
       URL = {https://doi.org/10.1090/tran/8504},
}

@MISC{stacks-project,
    AUTHOR = "Authors, The Stacks Project",
    SHORTHAND = {SP},
    TITLE = "Stacks Project",
    URL = "https://stacks.math.columbia.edu/"
}

@article {TZ1,
    AUTHOR = {Tonini, Fabio and Zhang, Lei},
     TITLE = {Algebraic and {N}ori fundamental gerbes},
   JOURNAL = {J. Inst. Math. Jussieu},
  FJOURNAL = {Journal of the Institute of Mathematics of Jussieu. JIMJ.
              Journal de l'Institut de Math\UTF{00E9}matiques de Jussieu},
    VOLUME = {18},
      YEAR = {2019},
    NUMBER = {4},
     PAGES = {855--897},
      ISSN = {1474-7480},
   MRCLASS = {14A20 (14L15 18F99)},
  MRNUMBER = {3963521},
       DOI = {10.1017/s147474801700024x},
       URL = {https://doi.org/10.1017/s147474801700024x},
}

@article{vdG15,
title = {Counting curves over finite fields},
journal = {Finite Fields and Their Applications},
volume = {32},
pages = {207-232},
year = {2015},
note = {Special Issue : Second Decade of FFA},
issn = {1071-5797},
doi = {https://doi.org/10.1016/j.ffa.2014.09.008},
url = {https://www.sciencedirect.com/science/article/pii/S1071579714001129},
author = {Gerard {van der Geer}}
}

@misc{Wang2011,
    AUTHOR = {Wang, Jonathan},
     TITLE = {The moduli stack of {$G$}-bundles},
      YEAR = {2011},
    EPRINT = {1104.4828},
 EPRINTTYPE = {arxiv},
 EPRINTCLASS = {math.AG},
       URL = {https://arxiv.org/abs/1104.4828},
}

@article {Waterhouse,
    AUTHOR = {Waterhouse, William C.},
     TITLE = {Abelian varieties over finite fields},
   JOURNAL = {Ann. Sci. \'{E}cole Norm. Sup. (4)},
  FJOURNAL = {Annales Scientifiques de l'\'{E}cole Normale Sup\'{e}rieure.
              Quatri\`eme S\'{e}rie},
    VOLUME = {2},
      YEAR = {1969},
     PAGES = {521--560},
      ISSN = {0012-9593},
   MRCLASS = {14.51},
  MRNUMBER = {265369},
MRREVIEWER = {M.\ J.\ Greenberg},
       URL = {http://www.numdam.org/item?id=ASENS_1969_4_2_4_521_0},
}

@incollection{VistoliDescent2005,
  author = {Vistoli, Angelo},
  title = {Grothendieck topologies, fibered categories and descent theory},
  booktitle = {Fundamental Algebraic Geometry: Grothendieck's FGA Explained},
  series = {Mathematical Surveys and Monographs},
  volume = {123},
  publisher = {American Mathematical Society},
  location = {Providence, RI},
  year = {2005},
  pages = {1--104},
  eprint = {math/0412512v4},
  eprinttype = {arxiv},
  note = {Revised author's manuscript, 2007; Chapter 4, Section 4.4},
  url = {https://arxiv.org/abs/math/0412512v4}
}

@book{MilneAG2022,
  author = {Milne, J. S.},
  title = {Algebraic Groups: The Theory of Group Schemes of Finite Type over a Field},
  publisher = {Cambridge University Press},
  year = {2022},
  note = {Corrected author's version of the 2022 printing},
  url = {https://www.jmilne.org/math/Books/iAG2022.pdf}
}

@book{MilneEtale1980,
  author = {Milne, J. S.},
  title = {\'{E}tale Cohomology},
  series = {Princeton Mathematical Series},
  volume = {33},
  publisher = {Princeton University Press},
  location = {Princeton, NJ},
  year = {1980},
  url = {https://www.jmilne.org/math/Books/et.html}
}

@article{Heinloth2010,
  author = {Heinloth, Jochen},
  title = {Uniformization of {$\mathcal G$}-bundles},
  journal = {Mathematische Annalen},
  volume = {347},
  year = {2010},
  pages = {499--528},
  doi = {10.1007/s00208-009-0443-4},
  eprint = {0711.4450v2},
  eprinttype = {arxiv},
  note = {Lemma numbering refers to the arXiv version of 28 October 2009},
  url = {https://arxiv.org/abs/0711.4450v2}
}

@misc{Kleiman2005,
  author = {Kleiman, Steven L.},
  title = {The Picard scheme},
  year = {2005},
  eprint = {math/0504020},
  eprinttype = {arxiv},
  url = {https://arxiv.org/abs/math/0504020}
}

@misc{AchterHowe2019,
  author = {Achter, Jeffrey D. and Howe, Everett W.},
  title = {Hasse--Witt and Cartier--Manin matrices: A warning and a request},
  year = {2017},
  note = {Author's manuscript of 29 October 2017},
  url = {https://www.math.colostate.edu/~achter/math/hwcm1017.pdf}
}

@misc{EGM,
  author = {Edixhoven, Bas and van der Geer, Gerard and Moonen, Ben},
  title = {Abelian Varieties},
  note = {Preliminary version of the first chapters},
  url = {https://van-der-geer.nl/AV.pdf}
}

\vspace{1.1em}

\end{document}